\documentclass[11pt]{amsart}

\usepackage[margin=1in]{geometry}  
\usepackage[T1]{fontenc}
\usepackage{graphicx}              
\usepackage{amsmath}               
\usepackage{amsfonts}              
\usepackage{amsthm}                
\usepackage{mathtools}
\usepackage{color}
\usepackage{tabulary}
\usepackage{caption}
\usepackage{subcaption}
\usepackage{amssymb}
\usepackage{todonotes}
\theoremstyle{plain}
\usepackage{mathptmx}
\usepackage{tikz-cd}
\usepackage{mathrsfs}
\usepackage{verbatim}
\usepackage{tikz}
\usetikzlibrary{positioning,arrows.meta,calc}
\usepackage{enumitem}

\newtheorem{thm}{Theorem}[section]
\newtheorem{lem}[thm]{Lemma}
\newtheorem{prop}[thm]{Proposition}
\newtheorem{cor}[thm]{Corollary}

\theoremstyle{definition}
\newtheorem{defn}[thm]{Definition}
\newtheorem{rmk}[thm]{Remark}

\newtheorem{fact}[thm]{Fact}
\newtheorem{example}[thm]{Example}

\newcommand{\NN}{\mathbb{N}}
\newcommand{\ZZ}{\mathbb{Z}}      
\newcommand{\QQ}{\mathbb{Q}}
\newcommand{\RR}{\mathbb{R}}      

\DeclareMathOperator{\Homeo}{Homeo}

\DeclareMathOperator{\Hom}{Hom}

\DeclareMathOperator{\PSL}{PSL}

\DeclareMathOperator{\ab}{ab}

\DeclareMathOperator{\BS}{BS}

\DeclareMathOperator{\Tor}{Tor}
\DeclareMathOperator{\rot}{rot}
\DeclareMathOperator{\im}{im}
\DeclareMathOperator{\pr}{pr}
\DeclareMathOperator{\eu}{eu}
\DeclareMathOperator{\Ext}{Ext}

\usepackage{hyperref}

\begin{document}

\title{Bi-circular orderability of central extensions of bi-orderable groups}

\author{Hyungryul Baik}
\address{Department of Mathematical Sciences, KAIST, 291 Daehak-ro, Yuseong-gu, Daejeon 34141, Republic of Korea}
\email{hrbaik@kaist.ac.kr}

\author{Wonyong Jang}
\address{Department of Mathematical Sciences, Seoul National University, 1 Gwanak-ro, Gwanak-gu, Seoul 08826, Republic of Korea}
\email{jangwy@snu.ac.kr}


\begin{abstract}
We characterize bi-circular orderability for central extensions of bi-orderable groups.
For such an extension $E$ with a torsion locally cyclic kernel $A$, we show that $E$ is bi-circularly orderable if and only if $A\cap[E,E]=1$. 
For a closed oriented surface $\Sigma_g$ of genus $g \geq 2$, we completely classify circular and bi-circular orderability for central extensions of $\pi_1(\Sigma_g)$ by $\ZZ / n \ZZ$.
If $r$ is the order of the extension class in $H^2 \left( \pi_1(\Sigma_g),\ZZ / n\ZZ \right) \cong \ZZ / n\ZZ$, then the least indices of bi-orderable and bi-circularly orderable subgroups are $nr$ and $r$, respectively. 
Every such extension, even one that is not circularly orderable, is virtually bi-orderable and contains no genuine generalized torsion elements. 
For central extensions of bi-orderable groups by infinite torsion locally cyclic groups, we prove that circular and bi-circular orderability coincide. 
If the kernel is also divisible, both properties are equivalent to the splitting of the extension. 
We also show that circular and bi-circular orderability coincide for locally nilpotent groups.
For locally virtually abelian or metabelian groups, the same holds in the absence of genuine generalized torsion elements.
\end{abstract}


\maketitle

\vspace{0.4cm}
\noindent \textbf{AMS Classification numbers (2020)} Primary: 20F60; Secondary: 06F15, 20E22, 20J06

\vspace{0.6cm}

\section{Introduction} \label{sec:intro}

The study of group orderings goes back to H\"older's theorem on Archimedean ordered groups \cite{holder1901axiome}.
Since then, various notions of orderability for groups have been introduced and continue to be actively studied.
For general accounts of this subject, see \cite{mura1977orderable}, \cite{deroin2014groups}, \cite{clay2016ordered}, and \cite{clay2023orderable}.\footnote{For partial orderability and locally-invariant orderability, see \cite{fuchs2011partially} and \cite{chiswell2006locally}, respectively.}
In this paper, we focus on left-orderability, bi-orderability, and their circular counterparts.
These group orderings have close connections with algebra, topology, and dynamics.
Left-orderability implies torsion-freeness, while bi-orderability implies local indicability \cite{levi1942ordered}, which in turn implies left-orderability \cite{burns1972note}.
In addition, every left-orderable group $G$ satisfies Kaplansky's zero-divisor conjecture; if $R$ is a ring without zero divisors, then $R[G]$ has neither zero divisors nor nontrivial units~\cite[Theorem~1.58]{clay2016ordered}.

An interesting connection of an ordering with $3$-manifolds is the \emph{$L$-space conjecture} of Boyer, Gordon, and Watson \cite{boyer2013spaces}.
The conjecture asserts that for an irreducible rational homology 3-sphere $M$ with nontrivial fundamental group, the fundamental group $\pi_1(M)$ is left-orderable if and only if $M$ is not an $L$-space (in the sense of Heegaard Floer homology).

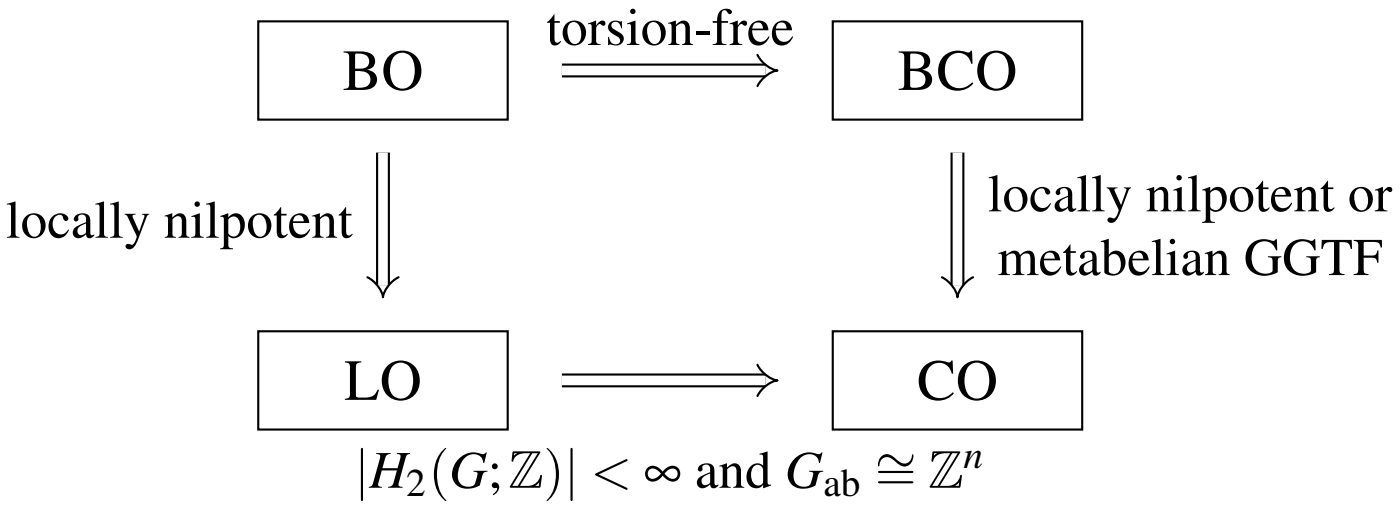
\begin{figure}[h!]
\centering
\begin{tikzpicture}[
  box/.style={
    draw,
    minimum width=1.65cm,
    minimum height=0.65cm
  },
  imp/.style={
    double equal sign distance,
    -{Implies},
    shorten <=#1,
    shorten >=#1
  },
  condition/.style={
    midway,
    font=\small,
    align=center,
    inner sep=1.5pt
  }
]
  \node[box] (BO)  at (0,   2.05) {BO};
  \node[box] (BCO) at (3.8, 2.05) {BCO};
  \node[box] (LO)  at (0,   0)    {LO};
  \node[box] (CO)  at (3.8, 0)    {CO};

  \draw[imp=10pt] (BO) --
    node[condition, above=3pt]
    {torsion-free} (BCO);

  \draw[imp=6pt] (BO) --
    node[condition, left=4pt]
    {locally nilpotent} (LO);

  \draw[imp=6pt] (BCO) --
    node[condition, right=4pt]
    {locally nilpotent or\\metabelian GGTF} (CO);

  \draw[imp=10pt] (LO) --
    node[condition, below=11pt]
    {$|H_2(G;\ZZ)|<\infty$ and
     $G_{\ab}\cong\ZZ^n$} (CO);

\end{tikzpicture}
\caption{Implications among LO, BO, CO, and BCO.
Each arrow holds unconditionally, and its label gives a sufficient condition for the converse.
Here, GGTF stands for genuine-generalized-torsion-free.
The condition for the equivalence between LO and CO can be found in \cite[Proposition 2.1]{ivanov2024non}.
Our contributions are sufficient conditions for the converse of the right vertical implication.
The locally nilpotent case is proved in Corollary~\ref{cor:local_nil CO-BCO} and the next case is covered by Corollary~\ref{cor:metabelian; BCO GGTF}.}
\label{Fig:Implications}
\end{figure}

A countable group is left-orderable if and only if it admits a faithful action on the line by orientation-preserving homeomorphisms. 
Circular orderability also has the analogous characterization with the circle in place of the line (Fact~\ref{LO&CO-DR}).
We abbreviate these two properties as LO and CO, respectively. 
Requiring the ordering to be invariant under both left and right multiplication defines bi-orderability (BO) in the linear case and bi-circular orderability (BCO) in the circular case.
Then the following implications are well known.
See Figure~\ref{Fig:Implications}.

For each implication, the converse does not hold.
However, every torsion-free BCO group is BO \cite[Proposition~3.2]{bell2021promoting}.
This gives a condition for the converse of the upper horizontal direction.
But the Promislow group shows why the same hypothesis does not suffice in the lower direction.
This group is torsion-free and circularly orderable but not left-orderable \cite[Example~4.14]{bell2021promoting}.
Bell, Clay, and Ghaswala proved that a group $G$ is left-orderable if and only if $G \times \ZZ / n \ZZ$ is circularly orderable for every $n \geq 2$ \cite[Theorem~1.1]{bell2021promoting}.

The right vertical arrow in Figure~\ref{Fig:Implications} suggests our main question.
\emph{When does a circularly orderable group admit a bi-invariant circular ordering?}
Note that if $G$ is bi-orderable, then $G \times \ZZ / n \ZZ$ is bi-circularly orderable.
The direct product is a split central extension.
Keeping the quotient group $G$ and the central kernel $\ZZ / n \ZZ$ fixed, we can vary the extension class. 
Can this destroy bi-circular orderability while preserving circular orderability?

By a theorem of \'Swierczkowski~\cite{swierczkowski1959BCO}, every bi-circularly orderable group $E$ has an injective homomorphism $\iota: E \hookrightarrow H \times S^1$ for some bi-orderable group $H$.
For a torsion element $t \in E$, $\iota(t) \in S^1$ so we have $\Tor(E) \cap [E,E]=1$, where $\Tor(E)$ denotes the set of torsion elements of $E$.
This condition appears in the following characterization theorem, stated in Russian in \cite[Theorem 2.3.5]{1Russ1}, where it is attributed to Zabarina and Pestov \cite{zbMATH04173247}.
Recall that a group is \emph{locally cyclic} if every finitely generated subgroup is cyclic.

\begin{thm}[Theorem 2.3.5 in \cite{1Russ1}, Theorem~\ref{BCO-characterization}] \label{BCO-characterization intro}
 Let $G$ be a group. Then $G$ is bi-circularly orderable if and only if all of the following conditions hold.
 \begin{enumerate}
    \item $\Tor(G) \cap [G,G]=1$,
    \item $\langle \Tor(G) \rangle$ is locally cyclic, and
    \item $G / \langle \Tor(G) \rangle$ is bi-orderable.
 \end{enumerate}
\end{thm}

We recall its statement here and give a proof in Section~\ref{sec:Alg.Char.}.
The condition $\Tor(G) \cap [G,G]=1$ plays a central role throughout this paper. 
As pointed out by Pestov \cite{1Russ1}, conditions $(2)$ and $(3)$, originally proposed by Zheleva \cite[Proposition~3]{zheleva1976cyclically}, are insufficient to characterize bi-circular orderability.
Even the additional assumption that $\Tor(G)$ is central, as in \cite[Theorem~5.10]{giraudet2018first}, does not suffice (see Remark~\ref{rmk:3conditions}).
Indeed, centrality does not prevent a nontrivial torsion element from lying in the commutator subgroup.
This distinction becomes particularly relevant in the study of central extensions of bi-orderable groups.

Consider a central extension $1 \to A \to E \to G \to 1$ of a bi-orderable group $G$ by a torsion locally cyclic group $A$. 
Since $\Tor(E)=A$, the only obstruction to bi-circular orderability is a nontrivial intersection $A\cap [E,E]$ by Theorem~\ref{BCO-characterization intro}. 
Equivalently, $E$ is bi-circularly orderable precisely when $A$ embeds in $E_{\ab}$ under the abelianization map.

For surface groups, we can compare this obstruction with the Euler class criterion for circular orderability. 
Let $\Pi_g$ be the fundamental group of a closed oriented surface of genus $g\geq 2$. 
This group is bi-orderable \cite[Theorem~3.11]{clay2016ordered}.
For $n \geq 1$ and $e \in \ZZ$, let $E(g,n,e)$ be the central extension of $\Pi_g$ by $\ZZ / n \ZZ$ with class $e \bmod n$ in $H^2(\Pi_g; \ZZ / n \ZZ) \cong \ZZ / n \ZZ$.
Its central generator $z$ satisfies $\prod_{i=1}^g[a_i,b_i]=z^e$; see \eqref{eq:general-surface-extension} in Section~\ref{subsec:surface-classification}.
Our main result determines which of these extensions are circularly orderable and which are bi-circularly orderable. 
Every such extension is virtually bi-orderable, even when it is not circularly orderable. 
We also compute the least indices of both bi-circularly orderable and bi-orderable subgroups.

\begin{thm}[Theorem~\ref{thm:surface-classification}] \label{thm:surface-classification intro}
Let $g\geq2$, $n\geq1$, $e\in\ZZ$, and $d=\gcd(n,e)$.
For
$$ E(g,n,e)=\left\langle a_i,b_i,z\ \left|\
 z^n=[z,a_i]=[z,b_i]=1,\quad
 \prod_{i=1}^g[a_i,b_i]=z^e\right.\right\rangle \quad (1 \leq i \leq g), $$
we have the following.
\begin{enumerate}
    \item $E(g,n,e)$ is bi-circularly orderable if and only if $n\mid e$.
    \item $E(g,n,e)$ is circularly orderable if and only if $n\mid e$ or $d\leq2g-2$.
    \item $E(g,n,e)$ does not contain a genuine generalized torsion element.
    \item The least indices of bi-circularly orderable and bi-orderable subgroups, respectively, are
\[
 \min_{H \leq E(g,n,e),\ H: \mathrm{BCO}}[E(g,n,e):H]=\frac n d,
 \qquad
 \min_{H \leq E(g,n,e),\ H: \mathrm{BO}}
 [E(g,n,e):H]=\frac{n^2}{d}.
\]
\end{enumerate}
\end{thm}

All three possibilities can occur for a fixed surface and kernel.
The split extension $E(2,6,0)$ is bi-circularly orderable, but $E(2,6,1)$ is only circularly orderable.
In addition, $E(2,6,3)$ is not circularly orderable.
In the presentation of $E=E(g,n,e)$ in~\eqref{eq:general-surface-extension}, the surface relation becomes $\prod_{i=1}^g[a_i,b_i]=z^e$, where $z$ generates the kernel $A$.
By abelianization, we get $A\cap [E,E]=\langle z^e\rangle$.
The order of this intersection is exactly the least index of a bi-circularly orderable subgroup of $E$.
For circular orderability, we first prove that $E(g,n,e)$ is circularly orderable if and only if the triple $(g,n,e)$ satisfies the congruence condition \eqref{eq:unit-euler-criterion}.
The defining relation of $E(g,n,e)$ gives the congruence in \eqref{eq:unit-euler-criterion},
and the Milnor--Wood inequality (Theorem~\ref{thm:Milnor-Wood}) gives the bound on $k$.
To obtain circular orderability from the condition, we use the fiber product and lexicographic circular order.
We point out that in both minima in $(4)$ of Theorem~\ref{thm:surface-classification intro}, the subgroup $H$ need not be normal in $E(g,n,e)$.

An element of infinite order is called a \emph{genuine generalized torsion element} if some nonempty product of its conjugates is the identity.
Such elements obstruct bi-circular orderability (Proposition~\ref{BCO-noGT}).
We can show that every $E(g,n,e)$ does not contain genuine generalized torsion elements.
From this perspective, we obtain the following corollary.

\begin{cor}[Corollary~\ref{CO-noGT-notBCO}] \label{CO-noGT-notBCO intro}
 There exist infinitely many finitely presented groups which are circularly orderable and do not contain genuine generalized torsion elements but are not bi-circularly orderable.
\end{cor}

Another such family is obtained by taking direct products of the one-relator group of Cai and Clay \cite[Theorem 1.2]{caiClay2025amalgams} with finite cyclic groups, using the left-orderability of torsion-free one-relator groups (see Remark~\ref{rmk:Cai-Clay ex.}).
For the surface extensions, we can also prescribe the least index of a bi-circularly orderable subgroup. 
Indeed, for any $g \geq 2$ and $n \geq 2$, the group $E(g,n,1)$ has the properties stated in Corollary~\ref{CO-noGT-notBCO intro}, and the least such index is $n$.

Let $1 \to A \to E \to G \to 1$ be a central extension.
Recall that when $G$ is bi-orderable and $A$ is torsion locally cyclic, $E$ is bi-circularly orderable if and only if $A \cap [E,E]=1$.
The obstruction $A \cap [E,E]$ also has a homological interpretation through the transgression map (see Section~\ref{subsec:BCO and H_2}).
This gives the following result.

\begin{thm}[Corollary~\ref{Central_Extension_Criterion3-Schur}]
 Let $G$ be a bi-orderable group with $H_2(G;\ZZ)=0$.
 Then, for every central extension
 $$ 1 \longrightarrow A \longrightarrow E \longrightarrow G \longrightarrow 1, $$
 where $A$ is a subgroup of $\QQ / \ZZ$, $E$ is bi-circularly orderable.
\end{thm}

Proposition~\ref{prop:abelian-fiber} gives a complementary description of the obstruction.
The intersection $A \cap [E,E]$ is trivial precisely when the extension is the fiber product of an abelian extension along $G \to G_{\ab}$.
When $A$ is infinite, the situation changes considerably.
In this case, circular orderability is equivalent to bi-circular orderability.

\begin{thm}[Theorem~\ref{thm:infinite-torsion-equivalence}]
Let $G$ be bi-orderable and let $A$ be an infinite torsion locally cyclic group.
For a central extension $1 \to A \to E \to G \to 1$, the following conditions are equivalent:
\begin{enumerate}
\item $E$ is circularly orderable;
\item $E$ is bi-circularly orderable;
\item $A\cap[E,E]=1$.
\end{enumerate}
Furthermore, if $A$ is also divisible, then these conditions are equivalent to the splitting of the extension.
\end{thm}

We emphasize that the above result is sharp; for a finite kernel $A$, recall that $E(2,6,1)$ is circularly orderable but not bi-circularly orderable.
Also, for an infinite but not divisible group $A$, a non-split bi-circularly orderable extension can be found in Remark~\ref{rmk:when A is not divisible}.
The key observation is that an infinite torsion locally cyclic group contains finite cyclic subgroups of arbitrarily large order. 
We use such subgroups in the center of a countable group to prove that the rotation number is a homomorphism (Lemma~\ref{lem:unbounded-central-torsion}). 
Since this homomorphism vanishes on the commutator subgroup and is injective on every finite cyclic subgroup, the desired conclusion follows. 
By passing to suitable countable subgroups, we extend the above result to groups of arbitrary cardinality.

Amenability also implies that the rotation number is a homomorphism \cite[Lemma~4.8]{bell2021promoting}.
So, $\Tor(G) \cap [G,G]=1$ for every amenable circularly orderable group $G$ (Lemma~\ref{CO CAG}).
Using the local property of bi-circular orderability (Lemma~\ref{Locally_BCO}), we obtain the following result, which gives one condition for the converse in the right vertical arrow in Figure~\ref{Fig:Implications}.

\begin{thm}[Corollary~\ref{cor:local_nil CO-BCO}]
 Let $G$ be a locally nilpotent group.
 Then $G$ is circularly orderable if and only if $G$ is bi-circularly orderable.
\end{thm}

For virtually abelian groups, a different obstruction can remain.
In fact, among circularly orderable groups that are locally virtually abelian or metabelian, a genuine generalized torsion element is the only obstruction to bi-circular orderability (Theorem~\ref{thm:locally-virtually-abelian} and Corollary~\ref{cor:metabelian; BCO GGTF}).
Summarizing the previous discussion, we have the following result.

\begin{thm} [Theorem~\ref{thm:locally-virtually-abelian} and Corollary~\ref{cor:metabelian; BCO GGTF}]
 Suppose that $G$ does not contain a genuine generalized torsion element.
 When $G$ is either locally virtually abelian or metabelian, $G$ is circularly orderable if and only if $G$ is bi-circularly orderable.
\end{thm}

The paper is organized as follows.
In Section~\ref{sec:prelim}, we recall several orderings on groups, generalized torsion elements, and locally cyclic groups.
In addition, we collect background on group extensions, group cohomology, and the Euler number.
We revisit the algebraic characterization of bi-circularly orderable groups, Theorem~\ref{BCO-characterization}, in Section~\ref{sec:Alg.Char.}.
Section~\ref{sec:Finite central ext.} applies the characterization to finite central extensions and classifies the surface extensions $E(g,n,e)$, including their least bi-circularly orderable and bi-orderable subgroup indices.
We then give the homological, cohomological, and fiber product interpretations and compare finite torsion kernels with the infinite case.
In Section~\ref{sec:InNilGp}, we provide several equivalent statements for bi-circular orderability in the class of locally nilpotent groups, locally virtually abelian groups, and metabelian groups.

\section{Preliminaries} \label{sec:prelim}

\subsection{Invariant orderings on groups}
We first recall several notions of orderability for groups and some elementary facts about them.
We begin with left-invariant and bi-invariant linear orderings.
\begin{defn}
 Let $G$ be a group.
 \begin{itemize}
    \item We say that $G$ is \emph{left-orderable} if $G$ admits a total ordering on $G$ which is invariant under left multiplication, that is, $x \prec y$ implies $gx \prec gy$.
    \item We say that $G$ is \emph{bi-orderable} if $G$ admits a total ordering on $G$ which is invariant under left and right multiplication, that is, $x \prec y$ implies $gxh \prec gyh$.
\end{itemize}
\end{defn}

\begin{defn}
 Let $X$ be a non-empty set.
A \emph{circular ordering} (also called a \emph{cyclic ordering}) on $X$ is a map $c:X^3 \to \{ -1 , 0 , 1 \}$ satisfying
\begin{itemize}
    \item $c^{-1}(0)=\{ (x_1,x_2,x_3) \in X^3 : x_i = x_j \textnormal{ for some } i \neq j \}$, and
    \item for all $x_1,x_2,x_3,x_4 \in X$, $c$ satisfies the following cocycle condition:
    $$ c(x_2,x_3,x_4)-c(x_1,x_3,x_4)+c(x_1,x_2,x_4)-c(x_1,x_2,x_3)=0. $$
\end{itemize}
\end{defn}
A circular ordering on a group can likewise be invariant under left multiplication, or under both left and right multiplication.

\begin{defn}
 Let $G$ be a group.
 \begin{itemize}
    \item We say that $G$ is \emph{circularly orderable} if $G$ admits a circular ordering on $G$ which is invariant under left multiplication, that is, $c(g_1,g_2,g_3) = c(ag_1,ag_2,ag_3)$.
    \item We say that $G$ is \emph{bi-circularly orderable} if $G$ admits a circular ordering on $G$ which is invariant under left and right multiplication, that is, $c(g_1,g_2,g_3) = c(ag_1b,ag_2b,ag_3b)$.
 \end{itemize}
\end{defn}

\begin{fact} \label{LO&CO}
Every left-orderable group is circularly orderable.
Similarly, every bi-orderable group is bi-circularly orderable.
\end{fact}

Example~4.14 in \cite{bell2021promoting} provides an example of a torsion-free circularly orderable group that is not left-orderable.
However, in the bi-invariant realm, such an example does not exist.

\begin{fact}[Proposition 3.2 in \cite{bell2021promoting}] \label{BO&BCO TF}
 A torsion-free bi-circularly orderable group is bi-orderable.
\end{fact}

For countable groups, left and circular orderabilities correspond to actions on one-dimensional manifolds.

\begin{fact}[Dynamical realization; Theorem 2.2.14 in \cite{calegari2004circular}] \label{LO&CO-DR}
 Let $G$ be a countable group. Then
 \begin{itemize}
    \item $G$ is left-orderable if and only if $G$ can be embedded into $\Homeo_+(\RR)$.
    \item $G$ is circularly orderable if and only if $G$ can be embedded into $\Homeo_+(S^1)$.
 \end{itemize}
\end{fact}

Bi-circular orderability also gives the following embedding, where $S^1=\RR/\ZZ$.

\begin{lem}[Theorem in \cite{swierczkowski1959BCO} and Theorem 3.1 in \cite{bell2021promoting}] \label{BCO_embedding}
 Let $G$ be a bi-circularly orderable group. Then there exists an injective homomorphism $\iota: G \to H \times S^1$ where $H$ is a bi-orderable group.
\end{lem}

It is well known that if $G$ and $H$ are left-orderable, then so is $G \times H$.
The same holds for bi-orderable groups.
However, there exist two circularly orderable groups $G$ and $H$ such that $G \times H$ is not circularly orderable.
This follows from the fact that every finite circularly orderable group is cyclic \cite[Theorem 1]{zheleva1976cyclically}.
Also, this fact implies that the direct product of two bi-circularly orderable groups need not be bi-circularly orderable.
Meanwhile, it is a well-known fact that the direct product of a left-orderable group and a circularly orderable group is circularly orderable.
The following bi-invariant analogue is a special case of \cite[Theorem 5]{zheleva1976cyclically}. 
We include a direct proof for completeness.

\begin{lem}[\cite{zheleva1976cyclically}] \label{BO_times_BCO}
 Let $G$ be a bi-orderable group and $H$ be a bi-circularly orderable group.
 Then the direct product $G \times H$ is a bi-circularly orderable group.
\end{lem}
\begin{proof}
 The usual lexicographic construction for the direct product of a left-orderable group and a circularly orderable group (see \cite[Section~2.2]{bell2021promoting}) also works in the bi-invariant setting. 
 Indeed, since the orderings on both factors are bi-invariant, the resulting lexicographic circular ordering on $G \times H$ is also bi-invariant.
\end{proof}

We close this subsection by recalling that all orderabilities in our discussion are local properties.
That is, $G$ is left-orderable if and only if every finitely generated subgroup of $G$ is left-orderable, and the same statement also holds for bi-orderability, circular orderability, and bi-circular orderability.
For the left-orderable group case, readers can find a proof in \cite[Theorem 1.44]{clay2016ordered}, and the same argument proves the case of bi-orderability.
We give the compactness argument for bi-circular orderability; omitting right-invariance gives the circular orderability case.

\begin{lem} \label{Locally_BCO}
 Let $G$ be a group.
 Then $G$ is bi-circularly orderable if and only if every finitely generated subgroup of $G$ is bi-circularly orderable.
\end{lem}
\begin{proof}
 The only if direction follows by restriction.
 Conversely, assume that every finitely generated subgroup of $G$ is bi-circularly orderable.
 Let $S=\{ -1,0,1 \}$ with the discrete topology.
 Consider $X:=S^{G^3}$, that is, the set of all functions from $G^3$ to $S$.
 Equip $X$ with the product topology.
 By Tychonoff's theorem, $X$ is compact.

 If we find a function $o:G^3 \to S$ satisfying
 \begin{itemize}
    \item $o(a,b,c)=0$ if and only if $|\{ a,b,c \}| \leq 2$, for all $a,b,c \in G$,
    \item $o(b,c,d)-o(a,c,d)+o(a,b,d)-o(a,b,c)=0$, for all $a,b,c,d \in G$, and
    \item $o(a,b,c)=o(gah,gbh,gch)$, for all $a,b,c,g,h \in G$,
 \end{itemize}
 then $G$ is bi-circularly orderable, by definition.
 Define
 \begin{align} \label{BCO-subspaces}
 \begin{split}
 A_{a,b,c} &:= \left\{ o \in X : o(a,b,c)=0 \Leftrightarrow |\{ a,b,c \}| \leq 2 \right\}, \\
 B_{a,b,c,d} &:= \left\{ o \in X : o(b,c,d)-o(a,c,d)+o(a,b,d)-o(a,b,c)=0 \right\}, \\
 C_{a,b,c,g,h} &:= \left\{ o \in X : o(a,b,c)=o(gah,gbh,gch) \right\}.
 \end{split}
 \end{align}
Then for each $a,b,c,d,g,h \in G$, the subspaces $A_{a,b,c}, B_{a,b,c,d}$, and $C_{a,b,c,g,h}$ are closed in $X$.
Now choose an arbitrary finite subset $F$ of $$ \{A_{a,b,c} : a,b,c \in G \} \cup \{ B_{a,b,c,d} : a,b,c,d \in G \} \cup \{ C_{a,b,c,g,h} : a,b,c,g,h \in G \}. $$
We then define $l(F) \subset G$ as the set of group elements appearing in the chosen subscripts.
For example, if we choose $F_1=\{ A_{g_1,g_2,g_3} , B_{g_1,g_4,g_5,g_2} \}$, then $l(F_1)=\{ g_1,g_2,g_3,g_4,g_5 \}$.
Since $F$ is finite, $l(F)$ is a finite subset of $G$.
Hence, $H := \langle l(F) \rangle$ is a finitely generated subgroup of $G$. By assumption, $H$ is bi-circularly orderable.
Let $o_H : H^3 \to S$ be a bi-invariant circular ordering on $H$.
Extend $o_H$ arbitrarily to $o_G:G^3 \to S$.
Note that $$ o_G \in \bigcap_{C \in F} C, $$
namely, the intersection of elements of $F$ is nonempty.
It means that the collection of closed subspaces $ \{ A_{a,b,c}, B_{a,b,c,d},C_{a,b,c,g,h} : a,b,c,d,g,h \in G \}$ satisfies the finite intersection property.
Since $X$ is compact, we obtain
$$ \left( \bigcap_{a,b,c \in G} A_{a,b,c} \right)\cap\left( \bigcap_{a,b,c,d \in G} B_{a,b,c,d} \right)\cap\left( \bigcap_{a,b,c,g,h \in G} C_{a,b,c,g,h} \right) \neq \emptyset. $$
Thus, we can choose a function $o:G^3 \to S$ in the above intersection.
Then $o$ satisfies all the conditions in \eqref{BCO-subspaces}, so $G$ is bi-circularly orderable.
\end{proof}

\subsection{Torsion elements in orderable groups}

Next, we introduce the notion of a generalized torsion element.
This concept is closely related to bi-orderability; the existence of a generalized torsion element obstructs bi-orderability.
We will then discuss the torsion set $\Tor(G)$.
We will prove that, under suitable assumptions, the set $\Tor(G)$ forms a subgroup.

An element $g \neq 1$ of $G$ is a \emph{generalized torsion element} if there are elements $h_1, \cdots, h_k \in G$ ($k \geq 1$) such that $\left(h_1^{-1}g{h_1}\right) \cdots \left(h_k^{-1} g {h_k}\right) = 1$.
A generalized torsion element is called \emph{genuine} if it has infinite order.
In other words, a genuine generalized torsion element is a generalized torsion element which is not a torsion element.
We say that a group $G$ is \emph{generalized-torsion-free} if $G$ does not contain generalized torsion elements. Clearly, $G$ is torsion-free when $G$ is generalized-torsion-free.
Similarly, a group $G$ is called \emph{genuine-generalized-torsion-free} if every generalized torsion element is a torsion element.
Ito \cite{ito2024group} calls such a group a $TR^*$-group.

Every left-orderable group is torsion-free. Similarly, every bi-orderable group is generalized-torsion-free.
Note that $\ZZ / n\ZZ$ is circularly orderable, so for any $n \in \NN$, there exists a circularly orderable group $G$ such that $G$ contains a torsion element of order $n$.
Unlike ordinary torsion elements, a genuine generalized torsion element obstructs bi-circular orderability.

\begin{prop} \label{BCO-noGT}
    If a group $G$ has a genuine generalized torsion element, then $G$ is not bi-circularly orderable.
\end{prop}
\begin{proof}
Suppose that a bi-circularly orderable group $G$ has a genuine generalized torsion element $g \in G$.
Due to Lemma~\ref{BCO_embedding}, we have an injective homomorphism $\iota: G \to H \times S^1$.

Write $\iota(g)=(h,k)$.
Each coordinate satisfies the same product-of-conjugates relation as $g$.
Since $H$ is bi-orderable, this implies $h=1$.
Since $S^1$ is abelian, the relation makes $k$ a torsion element.
Since $\iota$ is injective, $g$ is a torsion element, contrary to the assumption.
Therefore, $G$ cannot be bi-circularly orderable.
\end{proof}

Thus, every bi-circularly orderable group is genuine-generalized-torsion-free.
It is known that if $G$ is a nilpotent group or an $FC$-group, then $G$ is genuine-generalized-torsion-free \cite{bastos2024generalized}.

We also consider the set of torsion elements, $\Tor(G):= \{ g \in G : g^n=1 \textnormal{ for some } n \geq 1 \}$.
In general, $\Tor(G)$ is not a subgroup, but $\Tor(G)$ can be a subgroup under additional assumptions.
For example, this holds when $G$ is nilpotent \cite[Lemma 8.2.2]{epstein1992word} or genuine-generalized-torsion-free \cite[Corollary 1]{ito2024group}.
We will show that $\Tor(G)$ is a subgroup when $G$ is bi-circularly orderable in Lemma~\ref{BCO-Tor}.

\subsection{Locally cyclic groups}

We now recall the locally cyclic groups needed to describe the torsion in a bi-circularly orderable group.
A group $G$ is called \emph{locally cyclic} if every finitely generated subgroup of $G$ is cyclic.
For more details on locally cyclic groups, we refer to \cite[Chapter II.2]{schenkman1965group}.
We start with the following observation.

\begin{fact}[Chapter II.2 in \cite{schenkman1965group}]
 Every locally cyclic group embeds into $\QQ$ or $\QQ / \ZZ$.
 In particular, every torsion locally cyclic group is a subgroup of $\QQ / \ZZ$.
\end{fact}

We will use the following lemma to show that $\Tor(G)$ is a subgroup when $G$ is bi-circularly orderable.

\begin{lem} \label{LC-Tor}
 Let $G$ be a group.
 If $\langle \Tor(G) \rangle$ is locally cyclic, then $\Tor(G)$ is indeed a subgroup.
\end{lem}
\begin{proof}
 Choose $x,y \in \Tor(G)$. It suffices to show that $xy$ is an element of $\Tor(G)$.
 Since $\langle \Tor(G) \rangle$ is locally cyclic, the subgroup $\langle x,y \rangle$ is cyclic.
 Let $t$ be a generator of $\langle x,y \rangle$.
 Then, $x=t^n$ and $y=t^m$ for some $m,n \in \ZZ$.
 Since $x,y \in \Tor(G)$, $x^p=y^q=1$ for some $p,q \geq 1$.
 Thus, $\langle t \rangle$ is a finite cyclic group.
 Then $xy = t^{n+m}$ is a torsion element of $G$.
\end{proof}

\begin{lem} \label{BCO-Tor}
Let $G$ be a bi-circularly orderable group. Then $\Tor(G)$ is indeed a subgroup.
\end{lem}
\begin{proof}
By Lemma~\ref{BCO_embedding}, we have an injective homomorphism $\iota: G \to H \times S^1$.
Choose $g \in \Tor(G)$. Then since $H$ is bi-orderable, $\iota(g) \in \{ 1 \} \times S^1$.
Thus, $\iota(g) \in \{ 1 \} \times \QQ / \ZZ$.
Since $g$ is arbitrary, we have $\iota\left( \langle \Tor(G) \rangle \right) < \{ 1 \} \times \QQ / \ZZ$.
Since every subgroup and quotient group of a locally cyclic group is locally cyclic and $\QQ$ is a locally cyclic group, $\langle \Tor(G) \rangle$ is locally cyclic.
Now the desired result follows from Lemma~\ref{LC-Tor}.
\end{proof}

\begin{rmk}
Under the assumption of Lemma~\ref{LC-Tor} or Lemma~\ref{BCO-Tor}, $\Tor(G)$ is indeed a normal subgroup of $G$.
\end{rmk}

\subsection{Group extensions and cohomology} \label{prelim:Extension-Cohomology}

One of the key ingredients of this paper is a group extension.
We briefly review group extensions and the classification of central extensions via group cohomology.
For the detailed definitions and explanations, we refer to \cite{weibel1994introduction}.
Let $E$ be any group extension of $G$ by $A$,
\begin{equation} \label{prelim:group_extension}
 1 \longrightarrow A \overset{i}{\longrightarrow} E \overset{p}{\longrightarrow} G \longrightarrow 1.
\end{equation}
We say that a group extension is \emph{central} if $i(A)$ is contained in $Z(E)$.
We also use the notation $A < Z(E)$.
Recall that $A$ is abelian when a group extension is central.
It is a classical theorem that there exists a one-to-one correspondence between the equivalence classes of central extensions of $G$ by $A$ and the cohomology group $H^2(G;A)$.
If we treat only abelian groups, that is, $A$, $E$, $G$ are all abelian, then there exists a one-to-one correspondence between the equivalence classes of extensions of $G$ by $A$ and $\Ext^1_\ZZ(G,A)$.
In both cases, $[0] \in H^2(G;A)$ and $[0] \in \Ext^1_\ZZ(G,A)$ correspond to the direct product extension
$$ 1 \longrightarrow A \longrightarrow A \times G \longrightarrow G \longrightarrow 1. $$

This classification is natural in the quotient group.
If $f:H \to G$ is a homomorphism and \eqref{prelim:group_extension} is central, then the fiber product of $f$ and $p:E \to G$,
$$ H \times_G E :=\{(h,x)\in H \times E:f(h)=p(x)\}, $$
fits into a central extension of $H$ by $A$, and we have
\[
[H\times_G E]=f^* \left([E]\right) \in H^2(H;A),
\]
where $f^*:H^2(G;A) \to H^2(H;A)$ is induced by $f$.

For an abelian group $A$ and a general group $G$,
the universal coefficient theorem for cohomology gives a short exact sequence
\begin{equation} \label{prelim:UCT}
0 \longrightarrow \Ext_{\ZZ}^1(G_{\ab},A) \longrightarrow H^2(G;A) \longrightarrow \Hom(H_2(G;\ZZ),A) \longrightarrow 0,
\end{equation}
where $G_{\ab}=G/[G,G] \cong H_1(G;\ZZ)$.
Let $\Sigma_g$ be a closed connected oriented surface of genus $g\geq 2$, and put $\Pi_g=\pi_1(\Sigma_g)$.
The universal coefficient theorem \eqref{prelim:UCT} gives
$$ H^2(\Pi_g;A)\cong H^2(\Sigma_g;A)\cong A, $$
since $H_1(\Sigma_g;\ZZ)\cong\ZZ^{2g}$ and $H_2(\Sigma_g;\ZZ)\cong\ZZ$.
Also, recall that we can identify $H^2(\Pi_g;\ZZ)$ with $H^2(\Sigma_g;\ZZ)$ since $\Sigma_g$ is a $K(\Pi_g,1)$.
For $n\geq 1$, under these identifications, the coefficient homomorphism $\ZZ \to \ZZ / n\ZZ$ induces reduction modulo $n$ on the second cohomology.
Let $1 \to \ZZ \overset{i}{\to} E \to \Pi_g \to 1$ be a central extension with class $e \in \ZZ \cong H^2(\Pi_g;\ZZ)$, and put $z=i(1)$.
Then $E / \langle z^n\rangle$ with kernel identified with $\langle z \rangle / \langle z^n \rangle \cong \ZZ / n \ZZ$ has class $e \bmod n$.
This also follows directly by reducing a factor set modulo $n$.
Finally, if $q:\Sigma_h\to\Sigma_g$ is a connected finite covering of degree $m$,
with the induced orientation on $\Sigma_h$, then we have
\[
\langle q^* \left(\alpha\right),[\Sigma_h]\rangle = \langle \alpha,q_* \left([\Sigma_h] \right) \rangle  = m \langle \alpha,[\Sigma_g] \rangle \qquad \bigl(\alpha \in H^2(\Sigma_g;A) \bigr).
\]
Consequently, the restriction to a subgroup of index $m$ multiplies the extension class by $m$, in $\ZZ$ or $\ZZ/n\ZZ$.

\subsection{Euler class and Euler number} \label{prelim:Euler}

In Section~\ref{subsec:surface-classification}, we will characterize when a finite cyclic central extension of a surface group is circularly orderable or bi-circularly orderable.
For this, we recall the Euler class and the Euler number.
We also recall the interpretation of the Euler class through a central extension; see also~\cite[Section~2.3]{calegari2004circular}.

Identify $S^1$ with $\RR / \ZZ$, and let
$$ \widetilde{\Homeo}_+(S^1) =\{F\in\Homeo_+(\RR):F(x+1)=F(x)+1\}. $$
The projection to $S^1$ gives the following central extension
\begin{equation} \label{prelim:central-homeo}
1 \longrightarrow \langle T \rangle \cong \ZZ \longrightarrow\widetilde{\Homeo}_+(S^1)
\overset{p}{\longrightarrow} \Homeo_+(S^1) \longrightarrow 1, \qquad T(x)=x+1.
\end{equation}
Write $\eu \in H^2(\Homeo_+(S^1);\ZZ)$ for the class of this extension.
For a given action $\rho:G \to \Homeo_+(S^1)$, its \emph{Euler class} is defined by
$$
\eu(\rho):=\rho^* (\eu) \in H^2(G;\ZZ).
$$
Equivalently, it is the class of the central extension $1 \to \ZZ \to G_{\rho} \to G \to 1$ where $G_\rho$ is the fiber product of $\rho$ and $p$,
$$ G_\rho := \{(g,F)\in G\times\widetilde{\Homeo}_+(S^1):\rho(g)=p(F)\}. $$
In particular, $\eu(\rho)=0$ if and only if $\rho$ admits a homomorphic lift to $\widetilde{\Homeo}_+(S^1)$.

Let $\Sigma_g$ be a closed connected oriented surface of genus $g\geq 2$, and put $\Pi_g=\pi_1(\Sigma_g)$.
The \emph{Euler number} of an action $\rho:\Pi_g\to\Homeo_+(S^1)$ is defined by
\[
e(\rho):=\langle \eu(\rho),[\Sigma_g] \rangle \in \ZZ.
\]
The Euler number can also be computed as follows.
Choose standard generators $a_1,b_1,\cdots,a_g,b_g \in \Pi_g$ compatible with the orientation of $\Sigma_g$.
Consider lifts $A_i,B_i$ of $\rho(a_i),\rho(b_i)$, respectively.
So, $A_i, B_i \in \widetilde{\Homeo}_+(S^1)$ and $p\left( \prod_{i=1}^g [A_i,B_i] \right)$ is the identity.
Then
\[
\prod_{i=1}^{g}[A_i,B_i]=T^{e(\rho)}.
\]
The exponent is independent of the choices of lifts since $T$ is central; compare~\cite[Section~2.2]{funarWolff2005representations} for this description for $\PSL(2,\RR)$.
We will use the following fact about the Euler number.

\begin{thm} \label{thm:Milnor-Wood}
The Euler number $e(\rho)$ of an action $\rho$ of $\Pi_g$ on the circle satisfies $|e(\rho)|\leq2g-2$ (Milnor--Wood inequality, see \cite{wood1971bundles}).
Conversely, every integer in this interval is realized by a representation $\Pi_g \to \PSL(2,\RR)$ \cite[Theorem~B(i)]{goldman1988topological}.
\end{thm}

Recall that from $\PSL(2,\RR) < \Homeo_+(S^1)$ and \eqref{prelim:central-homeo}, we have the following central extension.
\begin{equation} \label{prelim:central-homeo-PSL}
 1 \longrightarrow \langle T \rangle \cong \ZZ \longrightarrow \widetilde{\PSL(2,\RR)}  \longrightarrow \PSL(2,\RR) \longrightarrow 1, \qquad T(x)=x+1.
\end{equation}

\section{Algebraic characterization of bi-circularly orderable groups} \label{sec:Alg.Char.}

We prove the algebraic characterization stated in \cite[Theorem 2.3.5]{1Russ1}; its attribution is discussed in the introduction.
\begin{thm}[Theorem 2.3.5 in \cite{1Russ1}] \label{BCO-characterization}
 Let $G$ be a group. Then $G$ is bi-circularly orderable if and only if all of the following conditions hold.
 \begin{enumerate}
    \item $\Tor(G) \cap [G,G]=1$,
    \item $\langle \Tor(G) \rangle$ is locally cyclic, and
    \item $G / \langle \Tor(G) \rangle$ is bi-orderable.
 \end{enumerate}
\end{thm}
\begin{proof}
Suppose that $G$ is bi-circularly orderable.
Recall that $\Tor(G)$ is a subgroup of $G$ (Lemma~\ref{BCO-Tor}).
Choose an embedding $\iota: G \to H \times S^1$ with $H$ bi-orderable, as in Lemma~\ref{BCO_embedding}.
Then $\iota(\Tor(G)) < \{ 1 \} \times S^1$.
Note that the abelianization of $M:= H \times S^1$ is $H_{\ab} \times S^1$.
Hence, $\iota \left ([G,G]\right) < [M,M] < H \times \{ 1 \}$.
Since $\iota$ is injective, we have $\Tor(G) \cap [G,G]=1$.

The proof of Lemma~\ref{BCO-Tor} also shows that $\Tor(G)$ is locally cyclic. This gives the second statement.

Let $q:H\times S^1\to H\times(S^1/(\QQ/\ZZ))$ be the quotient homomorphism.
Since $\iota$ is injective and $H$ is torsion-free, $\ker(q\circ\iota)=\Tor(G)$.
Thus, $G/\Tor(G)$ embeds into $H\times(S^1/(\QQ/\ZZ))$.
The group $S^1/(\QQ/\ZZ)\cong\RR/\QQ$ is torsion-free abelian and hence bi-orderable.
Therefore, $G/\Tor(G)$ is bi-orderable; see also the proof of \cite[Proposition 3.2]{bell2021promoting}.

Conversely, we assume that $G$ satisfies all conditions in the statement.
First, since $\langle \Tor(G) \rangle$ is locally cyclic, $\Tor(G)$ is indeed a normal subgroup and locally cyclic (Lemma~\ref{LC-Tor}).
Since $\Tor(G)$ is torsion and locally cyclic, there exists an injective homomorphism $$ i : \Tor(G) \to \QQ / \ZZ. $$
Since $\Tor(G) \cap [G,G]$ is trivial, we have an injective homomorphism $f:\Tor(G) \to G_{\ab}:=G/[G,G]$.
Note that $\QQ / \ZZ$ is a divisible group.
Thus, $\QQ / \ZZ$ is an injective $\ZZ$-module, so we obtain a homomorphism $\overline{i} : G_{\ab} \to \QQ / \ZZ$ such that $\overline{i} \circ f = i$.
Let $\widetilde{i} : G \to G_{\ab} \to \QQ / \ZZ$.
Define
$$ \Phi : G \to (G/ \Tor(G)) \times \QQ / \ZZ $$
by $g \mapsto \left( g \Tor(G) , \widetilde{i}(g) \right)$.
We claim that $\Phi$ is injective.
Recall that the kernel of $\Phi$ is contained in $\Tor(G)$.
Since $\overline{i}\circ f=i$ is injective, we obtain that $\ker(\Phi)$ is trivial. Thus, $\Phi$ is injective.
By assumption, $G/\Tor(G)$ is bi-orderable so the product
$$ (G/\Tor(G)) \times \QQ / \ZZ $$ is bi-circularly orderable by Lemma~\ref{BO_times_BCO}.
Therefore, $G$ is also bi-circularly orderable.
\end{proof}

\begin{rmk} \label{rmk:3conditions}
 Proposition 3 in \cite{zheleva1976cyclically} asserted that $G$ is bi-circularly orderable if and only if $\langle \Tor(G) \rangle$ is locally cyclic and $G/\Tor(G)$ is bi-orderable.
 In Theorem 5.10 in \cite{giraudet2018first}, the condition $\langle \Tor(G) \rangle < Z(G)$ is added.
As pointed out in \cite{1Russ1}, the two conditions in \cite[Proposition 3]{zheleva1976cyclically} are insufficient.
Even with the additional centrality condition, the criterion fails, as the following example shows.
For $n \geq 2$, consider the following group.
$$ H_n := \left\langle x,y,z \ \left| \ z^n=1 , [x,y]=z , [x,z]=[y,z]=1 \right.\right\rangle. $$
Namely, $H_n$ is the quotient group $H/\langle z^n \rangle$ where $H$ is the Heisenberg group and $z$ is a generator of the center.
Note that $\langle \Tor(H_n)\rangle \cong \ZZ / n \ZZ$ and $H_n/\langle \Tor(H_n)\rangle \cong \ZZ^2$, which is bi-orderable.
The presentation shows that $\Tor(H_n)$ is central.
Thus, $H_n$ satisfies the conditions.
Note that $\Tor(H_n) \cap [H_n,H_n] = \langle z \rangle \neq 1$.
Therefore, $H_n$ is not bi-circularly orderable.
\end{rmk}

We prove that if $G$ is bi-circularly orderable, then $\Tor(G) < Z(G)$.
This assertion follows directly from Lemma~\ref{BCO_embedding}.
We record a proof using only algebraic conditions in Theorem~\ref{BCO-characterization}.

\begin{lem} \label{Tor_in_center}
 Let $G$ be a bi-circularly orderable group.
 Then $\Tor(G) < Z(G)$.
\end{lem}
\begin{proof}
By Lemma~\ref{BCO-Tor}, $\Tor(G)$ is a normal subgroup of $G$.
By Theorem~\ref{BCO-characterization}, $\Tor(G) \cap [G,G]$ is trivial.
Consider $$w:=tgt^{-1}g^{-1} $$ for $t \in \Tor(G)$ and $g \in G$. Then $w \in [G,G]$.
Since $\Tor(G)$ is a normal subgroup of $G$, $gt^{-1}g^{-1} \in \Tor(G)$.
This implies that $w=t(gt^{-1}g^{-1})$ is also in $\Tor(G)$.
Since $\Tor(G) \cap [G,G]=1$, we get $w=1$.
Since $t$ and $g$ are arbitrary, we have $\Tor(G) < Z(G)$.
\end{proof}

\section{Central extensions of bi-orderable groups} \label{sec:Finite central ext.}

\subsection{Finite central extensions} \label{subsec:Finite central ext.}
Using Theorem~\ref{BCO-characterization}, we determine when a finite central extension of a bi-orderable group is bi-circularly orderable.
An extension of a bi-orderable group by a finite kernel must be central if it is bi-circularly orderable, by Lemma~\ref{Tor_in_center}.
We have the following result.

\begin{cor} \label{Central_Extension_Criterion}
 Let $G$ be a bi-orderable group.
 Then, for a central extension $$ 1 \longrightarrow \ZZ / n\ZZ \longrightarrow E \overset{\pi}{\longrightarrow} G \longrightarrow 1, $$
 $E$ is bi-circularly orderable if and only if $\ZZ / n\ZZ \cap [E,E]=1$.
\end{cor}
\begin{proof}
From Theorem~\ref{BCO-characterization}, it suffices to show that $\Tor(E) = \ZZ / n \ZZ$.
Clearly, $\ZZ / n \ZZ \subset \Tor(E)$.
Choose $t \in E - \ZZ / n \ZZ$. Then $\pi(t) \neq 1_G$.
Since $G$ is bi-orderable, $G$ is torsion-free.
Thus, $\pi(t^k) \neq 1_G$ for all $k \neq 0$.
This means $t \in E - \Tor(E)$. We have $\Tor(E) = \ZZ / n \ZZ$.
\end{proof}

\subsection{Surface extensions with arbitrary Euler parameter} \label{subsec:surface-classification}

The absence of genuine generalized torsion elements does not imply bi-circular orderability, even for finitely presented circularly orderable groups.
Cai and Clay provide a generalized-torsion-free non-bi-orderable one-relator group \cite[Theorem 1.2]{caiClay2025amalgams}.
This group is torsion-free, so it is left-orderable by Brodskii's local indicability theorem for torsion-free one-relator groups \cite{brodskii1984equations}.
A torsion-free bi-circularly orderable group is bi-orderable by Fact~\ref{BO&BCO TF}, so this example is not bi-circularly orderable.
See Remark~\ref{rmk:Cai-Clay ex.}.
In this subsection, we classify finite cyclic central extensions of surface groups and determine their least bi-circularly orderable subgroup and bi-orderable subgroup indices.
This investigation also provides infinitely many examples of genuine-generalized-torsion-free circularly orderable groups that are not bi-circularly orderable.

Fix integers $g\geq2$, $n\geq1$, and $e\in\ZZ$, and put $\Pi_g=\pi_1(\Sigma_g)$, where $\Sigma_g$ is a closed connected oriented surface of genus $g$.
Define
\begin{equation}\label{eq:general-surface-extension}
 E(g,n,e)=\left\langle a_i,b_i,z\ \left|\
 z^n=[z,a_i]=[z,b_i]=1,\quad
 \prod_{i=1}^g[a_i,b_i]=z^e\right.\right\rangle.
\end{equation}
Here and below, $1\leq i\leq g$ and $d := \gcd(n,e)>0$; in particular, $\gcd(n,0)=n$.

We first justify the order of the central generator $z$ for every integer $e$.
Take an oriented circle bundle over $\Sigma_g$ whose Euler number is $e$.
Such bundles are classified by $H^2(\Sigma_g;\ZZ) \cong \ZZ$.
Its fundamental group $\Gamma(g,e)$ has the following group presentation
\[
 \Gamma(g,e)=\left\langle a_i,b_i,z\ \left|\
 [z,a_i]=[z,b_i]=1,\quad\prod_{i=1}^g[a_i,b_i]=z^e
 \right.\right\rangle.
\]
This presentation is obtained by trivializing the bundle over the one-skeleton of the usual surface cell structure: the lift of its attaching word winds $e$ times around the fiber.
Since $\pi_2(\Sigma_g)=1$, the homotopy exact sequence of the bundle is
\begin{equation}\label{eq_central-extension2}
 \pi_2(\Sigma_g) \cong 1 \longrightarrow \langle z \rangle \cong \ZZ  \longrightarrow \Gamma(g,e) \longrightarrow \Pi_g \longrightarrow 1.
\end{equation}
Consequently, $E(g,n,e)=\Gamma(g,e)/\langle z^n\rangle$, and $z$ has order exactly $n$ in $E(g,n,e)$. We obtain
$$ 1 \longrightarrow \ZZ / n \ZZ \cong \langle z \rangle \longrightarrow E(g,n,e)
 \overset{\pi}{\longrightarrow} \Pi_g \longrightarrow 1. $$
The class of this extension is determined by $e\bmod n$ under $H^2(\Pi_g;\ZZ / n \ZZ)\cong \ZZ / n \ZZ$.

\begin{thm} \label{thm:surface-classification}
For the parameters above, the following statements hold.
\begin{enumerate}
    \item $E(g,n,e)$ is bi-circularly orderable if and only if $n\mid e$.
    \item $E(g,n,e)$ is circularly orderable if and only if $n\mid e$ or $d\leq2g-2$.
    \item $E(g,n,e)$ is genuine-generalized-torsion-free.
    \item The least indices of bi-circularly orderable and bi-orderable subgroups, respectively, are
\[
 \min_{H \leq E(g,n,e),\ H: \mathrm{BCO}}[E(g,n,e):H]=\frac n d,
 \qquad
 \min_{H \leq E(g,n,e),\ H: \mathrm{BO}}
 [E(g,n,e):H]=\frac{n^2}{d}.
\]
    Here, BO and BCO mean a bi-orderable subgroup and a bi-circularly orderable subgroup, respectively.
    In particular, every $E(g,n,e)$ is virtually bi-orderable, whether or not it is circularly orderable.
\end{enumerate}
\end{thm}

\begin{proof}[Proof of (1) and (3)]
We first show (1).
The surface group $\Pi_g$ is bi-orderable \cite[Theorem 3.11]{clay2016ordered}, hence torsion-free.
Thus $\Tor(E(g,n,e))=\langle z\rangle$.
Note that
\[
 E(g,n,e)_{\ab}\cong\ZZ^{2g}\oplus\ZZ/d\ZZ,
 \qquad
 \langle z\rangle\cap[E(g,n,e),E(g,n,e)]=\langle z^e\rangle.
\]
Recall that $d=\gcd(n,e)$.
By Corollary~\ref{Central_Extension_Criterion}, $E(g,n,e)$ is bi-circularly orderable if and only if
$$\langle z \rangle \cap [E(g,n,e),E(g,n,e)]=1. $$
By the previous computation, we have that $E(g,n,e)$ is bi-circularly orderable if and only if $z^e=1$, equivalently, $n \mid e$.
This completes the proof of (1).

To show (3), choose a generalized torsion element $x$ in $E(g,n,e)$.
Then $\pi(x) \in \Pi_g$ satisfies the same product-of-conjugates relation.
Since $\Pi_g$ is bi-orderable, $\pi(x)=1$.
Hence, $x$ is in $\ker(\pi)$, so $x \in \langle z \rangle \cong \ZZ / n\ZZ$.
Thus $x$ is a torsion element.
Since $x$ is arbitrary, we conclude that $E(g,n,e)$ contains no genuine generalized torsion elements.
\end{proof}

To prove (2), we express circular orderability as the congruence condition \eqref{eq:unit-euler-criterion} on Euler numbers, then reduce it to the stated gcd criterion.
This is the surface-group case of the criterion in \cite[Propositions 3.1 and 3.3]{clayGhaswala2021direct}.

\begin{proof}[Proof of (2)]
The case $n=1$ follows from the bi-orderability of $\Pi_g$, so we suppose $n>1$.
We first prove that the following statement is equivalent to the circular orderability of $E(g,n,e)$.
\begin{equation}\label{eq:unit-euler-criterion}
 \text{There exist }u\in(\ZZ/n\ZZ)^\times\text{ and }k\in\ZZ
 \text{ such that }|k|\leq2g-2\text{ and }k \equiv ue\pmod n.
\end{equation}

Suppose that $E(g,n,e)$ is circularly orderable.
Recall that it is countable, so $E(g,n,e)$ has a faithful orientation-preserving circle action.
A finite-order orientation-preserving circle homeomorphism is conjugate to a rotation;
choose coordinates in which $z$ acts by $x\mapsto x+u/n$, with $u$ a unit modulo $n$.
Since $z$ is central in $E(g,n,e)$, the action descends to an action of $E(g,n,e) / \langle z \rangle = \Pi_g$ on the quotient circle.
The quotient map is an $n$-fold covering with deck group $\langle z \rangle$.
If $\gamma \in E(g,n,e)$ acts trivially on the quotient circle, then $\gamma$ acts as a deck transformation.
Since the original action is faithful, we have $\gamma \in \langle z \rangle$.
Thus, the induced action of $\Pi_g$ on the quotient circle is also faithful.

Identify the quotient circle with $\RR/\ZZ$ and its $n$-fold cover with $\RR/n\ZZ$.
The chosen $z$ acts on the latter as $T^u$.
The original action identifies $E(g,n,e)$ with the group of all lifts of the quotient action to this cover:
Above each element, the lifts differ by exactly the deck group, all of which already occurs in $E(g,n,e)$.
If $k$ is the Euler number of the quotient action, the product of the commutators of lifts of its standard generators is $T^k$, whereas the presentation of $E(g,n,e)$ makes it $T^{ue}$ modulo $T^n$.
Thus, we obtain $k\equiv ue\pmod n$.
The Milnor--Wood inequality (see Theorem~\ref{thm:Milnor-Wood}) gives the required bound.

Conversely, assume \eqref{eq:unit-euler-criterion}, and choose a representation $\rho:\Pi_g\to\PSL(2,\RR)$ of Euler number $k$.
Let $P$ be the fiber product of $\rho$ and $\pr_n: \widetilde{\PSL(2,\RR)}/\langle T^n\rangle \twoheadrightarrow \PSL(2,\RR)$. Namely,
$$ P:=\left\{ (\gamma,M) \in \Pi_g \times \widetilde{\PSL(2,\RR)}/\langle T^n\rangle : \rho(\gamma)=\pr_n(M) \right\}.$$
Consider the projection onto the first factor $P \to \Pi_g$.
Note that this homomorphism is surjective since $\pr_n$ is surjective.
The kernel is $$ \left\{ (1,M) \in \Pi_g \times \widetilde{\PSL(2,\RR)}/\langle T^n\rangle : \rho(1)=\pr_n(M) \right\},$$
so it is isomorphic to $\ker(\pr_n) \cong \ZZ / n \ZZ$.
The kernel of $\pr_n$ is given by $\left\{ \overline{T^i} \in \widetilde{\PSL(2,\RR)}/\langle T^n\rangle : 0 \leq i < n \right\}$.
Since $\overline{T}$ is central in $\widetilde{\PSL(2,\RR)}/\langle T^n\rangle$, $\left(1,\overline{T}\right)$ is contained in $Z(P)$.
Thus, the following short exact sequence
$$ 1 \longrightarrow \ZZ / n\ZZ \longrightarrow P \longrightarrow \Pi_g \longrightarrow 1 $$ is central.
Since the Euler number of $\rho$ is $k$, we have the following group presentation.
\begin{equation*}
 P \cong \left\langle a_i,b_i,t\ \left|\
 t^n=[t,a_i]=[t,b_i]=1,\quad
 \prod_{i=1}^g[a_i,b_i]=t^k\right.\right\rangle.
\end{equation*}
Letting $z=t^u$ and using $k\equiv ue\pmod n$, we conclude that $P$ is isomorphic to $E(g,n,e)$.

So, there is a natural homomorphism $f: P \to \widetilde{\PSL(2,\RR)}/\langle T^n\rangle \hookrightarrow \Homeo_+(\RR/n\ZZ)$.
Then
$$ \ker(f) = \left\{ (\gamma,M) \in P : M = 1 \right\} = \left\{ (\gamma,1) \in P : \rho(\gamma)=1 \right\} = \ker(\rho) \times \{ 1 \}. $$
Since $\ker(f) \cong \ker(\rho) < \Pi_g$, the kernel of $f$ is bi-orderable and hence left-orderable.
Recall that the image of $f$ is circularly orderable.
By the lexicographic construction (for further details, see \cite[Section 2.2]{bell2021promoting}), the group $P$, and hence $E(g,n,e)$, is circularly orderable.

Lastly, it remains to verify that condition \eqref{eq:unit-euler-criterion} is equivalent to $n \mid e$ or $d \leq 2g-2$.
Assume \eqref{eq:unit-euler-criterion}.
Since $k \equiv ue \pmod n$, we have $\gcd(n,k)=\gcd(n,ue)$.
Since $\gcd(n,u)=1$, we get $\gcd(n,ue)=\gcd(n,e)=d$.
From $\gcd(n,k)=\gcd(n,e)=d$, when $k=0$, we obtain $\gcd(n,e)=n$, so $n \mid e$.
When $k \neq 0$, we have $d \leq |k|$ and by assumption, $|k| \leq 2g-2$.

Conversely, if $n\mid e$, then take $u=1$ and $k=0$.
Now, suppose $n \nmid e$ and $d \leq 2g-2$.
Write $e=da$ and $n=db$ with $b>1$ and $\gcd(a,b)=1$.
By the Chinese Remainder Theorem, we can find $u$ satisfying
$$
\begin{cases}
u \equiv a^{-1} & \pmod b \\
u \equiv 1 & \pmod {p_1} \\
\quad \cdots \\
u \equiv 1 & \pmod {p_l} \\
\end{cases}
$$
where $p_1, \cdots, p_l$ are all the distinct primes dividing $n$ but not $b$ (if there are no such primes, the single congruence $u \equiv a^{-1} \pmod b$ suffices).
Then $\gcd(u,n)=1$, so $u \in (\ZZ/n\ZZ)^\times$.
Since $ua \equiv 1 \pmod b$, we have $ue=uda \equiv d \pmod n$.
Hence, by taking $k=d$, the proof is complete.
\end{proof}

We now investigate the least indices of bi-circularly orderable and bi-orderable subgroups of $E(g,n,e)$.

\begin{proof}[Proof of (4)]
Let $\pi:E(g,n,e) \to \Pi_g$ be the quotient map, and put $m_0:=n/d$.
There is a connected cover of $\Sigma_g$ of every positive degree $m$:
for example, use the kernel of the epimorphism $\Pi_g \to \ZZ/m\ZZ$ taking $a_1$ to $1$ and all other generators to $0$.
Let $Q$ be the fundamental group of this covering.
By the discussion in Section~\ref{prelim:Extension-Cohomology}, the restriction of an extension class to $Q$ multiplies its evaluation on the oriented fundamental class by the degree $m$.
Namely, the corresponding extension class of $Q$ is $me$ in $H^2(Q;\ZZ / n\ZZ)$.
Therefore, the preimage of $Q$ in $E(g,n,e)$ splits precisely when $n \mid me$.
For $m=m_0$, the extension splits and $\pi^{-1}(Q) \cong \ZZ / n \ZZ \times Q$.
Hence, we find a bi-circularly orderable subgroup of index $m_0$ in $E(g,n,e)$.
Since $Q$ is bi-orderable, we find a bi-orderable subgroup of index $nm_0$ in $E(g,n,e)$.

For the lower bounds, let $H \leq E(g,n,e)$ be any finite-index bi-circularly orderable subgroup.
Put $L=\pi(H)$, $m=[\Pi_g:L]$, and $K=H\cap \ZZ / n \ZZ$, of order $s$.
Then $[E(g,n,e):H]=mn/s$.
We claim that $H \to L$ has a section without any normality assumption on $H$ in $E(g,n,e)$.
Choose lifts in $H$ of the usual surface generators of $L$, say $\alpha_i$ and $\beta_i$, and let $$c=\prod_i [\alpha_i,\beta_i] \in H.$$
The surface relation gives $c \in K$, and also $c \in [H,H]$.
Since $K$ is torsion and $H$ is bi-circularly orderable, Theorem~\ref{BCO-characterization} gives $c=1$.
Thus, the lifted generators define a homomorphic section $L \to H$, so the central extension $1 \to K \to H \to L \to 1$ splits.
By using $L \to H \hookrightarrow \pi^{-1}(L)$ as a section, we have the following split central extension $$ 1 \longrightarrow \ZZ / n \ZZ \longrightarrow \pi^{-1}(L) \longrightarrow L \longrightarrow 1. $$
Recall that $H \leq \pi^{-1}(L) \leq E(g,n,e)$.
By the previous discussion, we have $n\mid me$, or equivalently $m_0\mid m$.
Since $s\leq n$, this proves $[E(g,n,e):H]\geq m_0$.
If $H$ is bi-orderable, then it is torsion-free, so $s=1$, and the stronger bound $[E(g,n,e):H]\geq nm_0$ follows.
The subgroups constructed above attain both bounds.
The formulas also cover the cases of $e=0$, $e < 0$, and $n=1$.
\end{proof}

For $e=2-2g$, write $E_{g,n}:=E(g,n,2-2g)$.
By Theorem~\ref{thm:surface-classification}, these groups are circularly orderable and have no genuine generalized torsion elements, and they are bi-circularly orderable exactly when $n \mid (2g-2)$.
Here, circular orderability follows from $\gcd(n,2g-2) \leq 2g-2$.
Note that these groups are not nilpotent, since they surject onto $\Pi_g$.

\begin{cor}\label{CO-noGT-notBCO}
 There exist infinitely many finitely presented groups which are circularly orderable and do not contain genuine generalized torsion elements but are not bi-circularly orderable.
\end{cor}
\begin{proof}
Fix $g\geq2$ and let $n$ range over the positive integers not dividing $2g-2$.
The groups $E_{g,n}$ have the stated properties, and distinct $n$ give nonisomorphic groups since $\Tor(E_{g,n})\cong \ZZ / n \ZZ$.
\end{proof}

\begin{rmk} \label{rmk:Cai-Clay ex.}
Let $L$ be the Cai--Clay example above.
Then the direct product $L \times \ZZ / n \ZZ$ is circularly orderable and contains no genuine generalized torsion elements but is not bi-circularly orderable.
Recall that $L$ is a torsion-free one-relator group, so it is left-orderable.
Thus, $L\times \ZZ / n \ZZ$ is circularly orderable \cite[Theorem 1.1]{bell2021promoting}.
If $L \times \ZZ / n \ZZ$ is bi-circularly orderable, then so is $L$.
Since $L$ is torsion-free and bi-circularly orderable, $L$ is bi-orderable.
Hence, $L \times \ZZ /n \ZZ$ is not bi-circularly orderable.
Clearly, $L \times \ZZ / n\ZZ$ is genuine-generalized-torsion-free since $L$ is generalized-torsion-free.

For the surface extensions, the circular orderability criterion depends on $d=\gcd(n,e)$, rather than the size of the displayed integer $e$.
For example, $E(2,6,3)$ is not circularly orderable although it has no genuine generalized torsion elements and is virtually bi-orderable;
$E(2,7,3)$ is circularly orderable but not bi-circularly orderable.
Thus, the criterion cannot be replaced by the bound $|e|\leq2g-2$ on the displayed integer parameter.
\end{rmk}

\begin{rmk}
The integral extension $\Gamma(g,e)$ in \eqref{eq_central-extension2} is bi-orderable for every $e$.
We can order its quotient $\Pi_g$ bi-invariantly and its central kernel $\ZZ$ in the usual way.
The lexicographic positive cone is invariant under conjugation, giving a bi-ordering on $\Gamma(g,e)$.
For $e=2-2g$, this group is the full preimage $\widetilde\Gamma$ of an appropriately oriented Fuchsian surface group in \eqref{prelim:central-homeo-PSL}.
\end{rmk}

\subsection{Bi-circular orderability and the Schur multiplier} \label{subsec:BCO and H_2}

In contrast to Section~\ref{subsec:Finite central ext.} and Section~\ref{subsec:surface-classification} (a finite extension case), we will investigate a central extension with a general torsion locally cyclic kernel.
In this subsection, we interpret the preceding criterion in terms of the Schur multiplier $H_2(G;\ZZ)$.
Let $1\to A\to E\overset\pi\to G\to1$ be a central extension, with a bi-orderable group $G$ and a torsion locally cyclic group $A$.
Since $G$ is torsion-free, $\Tor(E)=A$, so Theorem~\ref{BCO-characterization} gives
\begin{equation*}
 E\text{ is bi-circularly orderable}\quad\Longleftrightarrow\quad A\cap[E,E]=1.
\end{equation*}
The intersection condition above can also be expressed in group homology.
The $5$-term exact sequence is given by
$$H_2(E;\ZZ) \longrightarrow H_2(G;\ZZ) \overset{d}{\longrightarrow} H_1(A ; \ZZ)_G \overset{j}{\longrightarrow} H_1(E;\ZZ) \longrightarrow H_1(G;\ZZ) \longrightarrow 0, $$
where $d$ is the transgression map.
Since the extension is central, $G$ acts trivially on $A$, so we get
$$H_2(E;\ZZ) \longrightarrow H_2(G;\ZZ) \overset{d}{\longrightarrow} A \overset{j}{\longrightarrow} E/[E,E] \longrightarrow G/[G,G] \longrightarrow 0. $$
Recall that $A$ is abelian.
Since the sequence is exact, we have $\im(d)=\ker(j)$.
Hence, we get $A \cap [E,E]=1$ if and only if $\ker(j)=\im(d)=1$.
Thus, $E$ is bi-circularly orderable if and only if the transgression map $d: H_2(G;\ZZ) \to A$ is trivial.
Therefore, we obtain the following criterion.

\begin{cor} \label{Central_Extension_Criterion3-Schur}
 Let $G$ be a bi-orderable group with $H_2(G;\ZZ)=0$.
 Then, for every central extension $$ 1 \longrightarrow A \longrightarrow E \longrightarrow G \longrightarrow 1, $$
 where $A$ is a subgroup of $\QQ / \ZZ$, $E$ is bi-circularly orderable.
\end{cor}
\begin{rmk}
 There are many bi-orderable groups with trivial Schur multiplier, $H_2(G;\ZZ)=0$.
 These examples include free groups $F_n$, $\BS(1,n)$ for $n \geq 2$ \cite[(5.3)]{robinson2010recent}, and the figure-eight knot group (\cite[Proposition 4.16]{clay2016ordered} and \cite[Section 14.6]{hillman2002four}).
 Furthermore, we can find an acyclic (meaning that all $H_i(G;\ZZ)$ vanish when $i \geq 1$) bi-orderable group.
 In \cite{berrick2011acyclic}, the construction of a perfect locally free group is given, and Lemma 2.1 in that paper says that perfect locally free groups are acyclic.
 Such a group is also bi-orderable, since every finitely generated subgroup is free.
\end{rmk}

\begin{example} \label{ex:nontrivial with H_2=0}
 We point out that the extension in Corollary~\ref{Central_Extension_Criterion3-Schur} can be nontrivial.
 Consider the extension
 $$  1 \longrightarrow \ZZ / 2\ZZ \longrightarrow E \longrightarrow \BS(1,3) \longrightarrow 1 $$
 with $E = \left\langle a,b,z \ \left| \  z^2=[a,z]=[b,z]=1, b^{-1}ab=a^3z \right.\right\rangle.$
 Here, $\langle z \rangle \cong \ZZ / 2\ZZ \subset Z(E)$ and $E/\langle z \rangle \cong \BS(1,3)$.
 Abelianizing the presentation gives $2z=0$ and $2a+z=0$, with $b$ free.
 Hence, we obtain
\[
 E_{\ab}\cong\ZZ\oplus\ZZ/4\ZZ,
 \qquad (\ZZ/2\ZZ\times\BS(1,3))_{\ab}
 \cong\ZZ\oplus(\ZZ/2\ZZ)^2.
\]
Thus, the two groups are not isomorphic.
 Due to Corollary~\ref{Central_Extension_Criterion3-Schur}, we have that $E$ is bi-circularly orderable.
 This conclusion also follows from Theorem~\ref{BCO-characterization} with $\langle z \rangle \cap [E,E]=1$.
 An explicit embedding $E \to S^1 \times \BS(1,3)$ is given by
$$a \mapsto \left(\frac{1}{4}+\ZZ,A\right), \quad b \mapsto \left(0+\ZZ,B\right), \quad z \mapsto \left(\frac{1}{2}+\ZZ,1\right) ,$$
where $\BS(1,3) = \left\langle A,B \ \left| \ B^{-1}AB=A^3 \right.\right\rangle$ and $S^1=\RR / \ZZ$.
\end{example}

\subsection{Fiber products and infinite torsion kernels} \label{subsec:infinite-torsion}

In this subsection, we interpret the preceding criterion in terms of fiber products.
As in Section~\ref{subsec:BCO and H_2}, let $1\to A\to E\overset\pi\to G\to1$ be a central extension, with $G$ bi-orderable and $A$ torsion locally cyclic.
Since $G$ is torsion-free, $\Tor(E)=A$, so Theorem~\ref{BCO-characterization} gives
\begin{equation} \label{eq:torsion-kernel-criterion}
 E\text{ is bi-circularly orderable} \quad \Longleftrightarrow \quad A \cap[E,E]=1.
\end{equation}
Proposition~\ref{prop:abelian-fiber} gives two further descriptions of this obstruction, one in terms of a fiber product and the other in terms of the extension class.
From a central extension $1 \to A \to E \overset\pi\to G \to 1$, we get a homomorphism $\pi_{\ab}:E_{\ab} \to G_{\ab}$.
Let $P$ be the fiber product of the abelianization map $G \to G_{\ab}$ and $\pi_{\ab}:E_{\ab} \to G_{\ab}$, namely,
$$P:= \left\{ (g,b) \in G \times E_{\ab} : [g] = \pi_{\ab}(b)  \right\}.$$
Then there exists a natural homomorphism $f:E \to P$ defined by $x \mapsto (\pi(x),[x])$.

\begin{prop} \label{prop:abelian-fiber}
With the above assumptions and notation, the following are all equivalent.
\begin{enumerate}
    \item $E$ is bi-circularly orderable.
    \item $A \cap[E,E]=1$.
    \item The homomorphism $f:E \to P$ is an isomorphism.
    \item The extension class belongs to the canonical subgroup $\Ext^1_{\ZZ}(G_{\ab},A)\subset H^2(G;A)$.
\end{enumerate}
\end{prop}
\begin{proof}
By \eqref{eq:torsion-kernel-criterion}, (1) and (2) are equivalent.
We will prove that (2) is equivalent to (3).
Note that the kernel of $f$ is given by
$$ \ker (f) = \left\{ x \in E : \pi(x)=1, [x]=0 \right\} = A \cap [E,E]. $$
This gives (3) $\Rightarrow$ (2).
Conversely, suppose $A \cap [E,E]=1$.
Recall that $\ker (f) = A \cap [E,E]$, so $f$ is injective.
To show that $f$ is surjective, choose $(g,b) \in P$.
Pick a lift $x \in E$ of $g$.
Consider $b-[x] \in E_{\ab}.$
Then
\begin{align*}
 \pi_{\ab}(b-[x]) &= \pi_{\ab}(b)-\pi_{\ab}([x]) \\
 &= [g] - \pi_{\ab}([x]) \qquad (\text{since } (g,b) \in P) \\
 &= 0.
\end{align*}
Thus, $b-[x] \in \ker(\pi_{\ab})$.
The abelianization gives an exact sequence $0 \to A \to E_{\ab} \overset{\pi_{\ab}}{\to} G_{\ab} \to 0$.
Hence, $b-[x] = a$ for some $a \in A$.
Then $f(ax)=\left( \pi(ax),[ax] \right) = (\pi(x),a+[x])=(g,b)$.
This means that $f$ is surjective.
Therefore, $f$ is an isomorphism.

Finally, we will show (2) $\iff$ (4).
Assume $A \cap [E,E]=1$.
Then from a central extension $1 \to A \to E \overset{\pi}{\to}G \to 1$, we get an abelian extension $$0 \longrightarrow A \longrightarrow E_{\ab} \longrightarrow G_{\ab} \longrightarrow 0.$$
Recall that abelian extensions of $G_{\ab}$ by $A$ are classified by $\Ext^1_{\ZZ}(G_{\ab},A)$, so let $[E_{\ab}] \in \Ext^1_{\ZZ}(G_{\ab},A)$ be the corresponding extension class.
Also, let $[E] \in H^2(G;A)$ be the extension class of $1 \to A \to E \to G \to 1$.
Recall that the universal coefficient theorem gives us the following short exact sequence.
\[
0\longrightarrow \Ext^1_{\ZZ}(G_{\ab},A) \longrightarrow H^2(G;A) \longrightarrow\Hom(H_2(G;\ZZ),A)\longrightarrow 0.
\]
Also, $f$ induces $[E]=[P]$ in $H^2(G;A)$.
From \cite[Exercise 6.6.4]{weibel1994introduction}, we obtain $[P]=q^*(j([E_{\ab}]))$ in $H^2(G;A)$ where $q:G \to G_{\ab}$ and $j:\Ext^1_{\mathbb{Z}}(G_{\ab},A) \to H^2(G_{\ab};A)$.
From the naturality of the algebraic universal coefficient sequences, the following diagram commutes.
\[
\begin{tikzcd}[column sep=large, row sep=large]
\Ext^1_{\mathbb{Z}}(G_{\ab},A)
    \arrow[hook]{r}{j}
    \arrow[equal]{d}
&
H^2(G_{\ab};A)
    \arrow{d}{q^*}
\\
\Ext^1_{\mathbb{Z}}(G_{\ab},A)
    \arrow[hook]{r}{i}
&
H^2(G;A)
\end{tikzcd}
\]
This diagram implies $q^* \circ j = i$.
Therefore, $[E]=[P]=q^*(j([E_{\ab}]))=i([E_{\ab}])$.
This means that the extension class of $E$ is actually contained in $\Ext^1_{\ZZ}(G_{\ab},A)$.

Conversely, suppose that the extension class $[E] \in H^2(G;A)$ of $1 \to A \to E \to G \to 1$ is contained in $\Ext^1_{\ZZ}(G_{\ab},A)$.
Then there exists an abelian extension
$$ 0 \longrightarrow A \overset{\iota}{\longrightarrow} T \overset{r}{\longrightarrow} G_{\ab} \longrightarrow 0 $$
such that its extension class is $[T] \in \Ext^1_{\ZZ}(G_{\ab},A)$ and $[E]=i([T])$.
Consider the fiber product $F$ of the surjections $G \to G_{\ab}$ and $r:T \to G_{\ab}$.
Then we have the following central extension
$$ 1 \longrightarrow A \longrightarrow F \longrightarrow G \longrightarrow 1. $$
By the previous argument, we obtain $[F]=q^*(j([T]))$ in $H^2(G;A)$.
So, we have $[F]=i([T])=[E]$.
This gives an isomorphism of extensions $$E \cong F = \left\{ (g,t) \in G \times T:[g]=r(t)  \right\}.$$
Choose an isomorphism of extensions $\phi:E \to F$ and let $h=\pr_T \circ \phi:E \to T$ where $\pr_T:F \to T$ is the projection onto the second factor.
Since $T$ is abelian, $h([E,E])=0$.
So, for every $x \in A \cap [E,E]$, we have $h(x)=0$.
Note that $h|_{A}=\iota$, and the map $\iota$ is injective.
Since $h|_A$ is injective, we conclude that $x$ is the identity.
Thus, $A \cap [E,E]=1$.
\end{proof}

An infinite torsion locally cyclic group contains finite cyclic subgroups of arbitrarily large order.
When this group is central, these subgroups constrain a circle action as follows.

\begin{lem} \label{lem:unbounded-central-torsion}
Let $L$ be a countable circularly orderable group.
If its center contains finite cyclic subgroups of unbounded order, then for every faithful orientation-preserving action $\rho:L \to \Homeo_+(S^1)$, the map $\rot \circ \rho$ is a homomorphism.
In particular, $\Tor(L)\cap[L,L]=1$.
\end{lem}
\begin{proof}
Let $\rho: L \to \Homeo_+(S^1)$ be any faithful action of $L$.
For $f \in L$, we get a homeomorphism $F \in \Homeo_+(\RR)$ which is a lift of $\rho(f)$.
Note that for such a lift $F$, $F(x+1)=F(x)+1$.
Consider its translation number
$$ \tau(F) := \lim_{j\to\infty}\frac{F^j(0)-0}{j} \in \RR. $$
Note that this limit always exists and is invariant under conjugacy by lifts of orientation-preserving circle homeomorphisms.
In particular, $[\tau(F)] \in \RR / \ZZ$ is the rotation number of $\rho(f)$.
For details, we refer to \cite[pp. 183--184]{mann2019characterization} and \cite[pp. 349--350]{ghys2001groups}.

Let $C$ be a cyclic subgroup of order $r$ with $C<Z(L)$.
Up to conjugacy, the action of $C$ is given by rotations $R_{a/r}(x)=x+\frac{a}{r}$ on $\RR / \ZZ$ for $a=0,1,2, \cdots,r-1$.
Thus, for any lift $F$ of $\rho(f)$, $F(x+1/r)-F(x)-1/r$ is a constant integer $m$.
Iterating this equation $r$ times and using $F(x+1)=F(x)+1$, we have $rm=0$, so $m=0$.
This means that $F$ commutes with translation by $1/r$.
Hence, the displacement function $F(x)-x$ is periodic with period $1/r$.
Since $\rho(f)$ is orientation-preserving for $f \in L$, the lift $F(x)$ is an increasing function.
So, for all $x,y \in \RR$ with $x \leq y < x+\frac{1}{r}$, we have $0 \leq F(y)-F(x) \leq \frac{1}{r}$.
This inequality follows from the fact that $F(x)-x$ is periodic with period $1/r$.
Thus,
\begin{equation} \label{eq:1/r}
-\frac{1}{r} \leq \left(F(y)-y\right)-\left(F(x)-x\right) \leq \frac{1}{r}.
\end{equation}
Since $F(x)-x$ has period $\frac{1}{r}$, indeed, the inequality \eqref{eq:1/r} holds for arbitrary $x,y \in \RR$.
Note that for each $j$, $$ \frac{F^j(0)-0}{j} - \left(F(x)-x \right)=\frac{1}{j} \sum_{k=0}^{j-1} \left( F^{k+1}(0)-F^k(0) - \left( F(x)-x \right) \right). $$
From this, we obtain the following inequality.
\begin{align}
\begin{split}
 \left| \frac{F^j(0)-0}{j} - \left(F(x)-x\right) \right| &\leq \frac{1}{j} \sum_{k=0}^{j-1} \left| F^{k+1}(0)-F^k(0)-\left( F(x)-x \right) \right| \\
 &= \frac{1}{j} \sum_{k=0}^{j-1} \left| \left( F(F^{k}(0))-F^k(0) \right)-\left( F(x)-x \right) \right| \\
 & \leq \frac{1}{j} \sum_{k=0}^{j-1} \frac{1}{r} \qquad (\text{by } \eqref{eq:1/r}) \\
 &= \frac{1}{r}.
\end{split}
\end{align}
Letting $j \to \infty$, we obtain that
\[
 |\tau(F)-(F(x)-x)|\leq \frac{1}{r} \quad \text{for all }x.
\]
For two lifts $F_1$ and $F_2$, we have
\[
 F_1F_2(x)-x= \left( F_1\left(F_2(x) \right)-F_2(x)\right)+\left(F_2(x)-x\right).
\]
This identity provides
\[
 |\tau(F_1F_2)-\tau(F_1)-\tau(F_2)|\leq 3/r.
\]
Due to the conjugacy invariance of the translation number, this inequality holds for the originally fixed lifts, independently of the conjugacy chosen for $r$.
Since such $r$ are unbounded, the defect is zero.
Therefore, the rotation number is a homomorphism.
Note that the kernel of the rotation number homomorphism contains $[L,L]$, whereas a non-identity finite-order orientation-preserving circle homeomorphism has nonzero rotation number.
Now, faithfulness gives $\Tor(L) \cap [L,L]=1$.
\end{proof}

Lemma~\ref{lem:unbounded-central-torsion} also follows from classical circle centralizer theory; see \cite[Lemmas 2.3.4 and 2.3.8, Exercise 2.3.22(ii)]{navas2009circle}.
More precisely, let $L$ be a group as in Lemma~\ref{lem:unbounded-central-torsion} and $\rho:L \to \Homeo_+(S^1)$ be a faithful action of $L$.
Since this action has no finite orbit, up to collapsing, we have a minimal action $\widetilde{\rho}:L \to \Homeo_+(S^1)$ such that $\rho$ is semiconjugate to $\widetilde{\rho}$, that is, $p \circ \rho(g)=\widetilde{\rho}(g) \circ p$.
Semiconjugacy preserves rotation numbers. Also, $\rho(c)$ and $\widetilde{\rho}(c)$ have the same order when they have finite order.
Put $\Gamma:=\widetilde{\rho}(L)$.
By Lemma 2.3.4, the action is either equicontinuous or expansive.
By Lemma 2.3.8, Exercise 2.3.22(ii), and the assumption on the center of $L$, the action cannot be expansive.
Since a minimal equicontinuous action on $S^1$ is conjugate to a group of rotations, the map $g \mapsto \rot\left( \widetilde{\rho}(g) \right)$ is a homomorphism.
Thus, $g \mapsto \rot\left( \rho(g) \right)$ is a homomorphism.
For terminology and detailed accounts, we refer to \cite{navas2009circle}.

Combining this observation with the algebraic characterization gives the following theorem.
For $A= \QQ / \ZZ$, the implication from (3) to splitting is already contained in \cite[Theorem 2.3.8]{1Russ1}.

\begin{thm} \label{thm:infinite-torsion-equivalence}
Let $G$ be bi-orderable and let $A$ be an infinite torsion locally cyclic group.
For a central extension $1 \to A \to E \to G \to 1$, the following conditions are equivalent:
\begin{enumerate}
\item $E$ is circularly orderable;
\item $E$ is bi-circularly orderable;
\item $A\cap[E,E]=1$.
\end{enumerate}
Furthermore, if $A$ is also divisible, then these conditions are equivalent to the splitting of the extension.
In particular, this applies to $A=\QQ/\ZZ$ and to every Pr\"ufer $p$-group.
No countability assumption on $E$ or $G$ is required.
\end{thm}
\begin{proof}
The equivalence of (2) and (3) follows from Equation~\eqref{eq:torsion-kernel-criterion}, and (2) implies (1).
We will show that (1) implies (3).
Suppose that $E$ is circularly orderable, and choose $a \in A \cap [E,E]$.
Since a torsion locally cyclic group embeds into $\QQ/\ZZ$, $A$ is countable.
Since $A$ is infinite, it has finite cyclic subgroups of unbounded order.
Write $a$ as a finite product of commutators, $$a = [e_1,e_2] \cdots [e_{2m-1},e_{2m}],$$ where $e_1,\cdots,e_{2m} \in E$.
Let $L$ be the subgroup of $E$ generated by $A$ and $e_1,\cdots,e_{2m}$.
Obviously, $L$ is countable.
Since $L<E$, $L$ is circularly orderable.
From $A < Z(L)$, the center of $L$ contains finite cyclic subgroups of unbounded order.
By construction, $a \in \Tor(L) \cap [L,L]$.
By Lemma~\ref{lem:unbounded-central-torsion}, $\Tor(L) \cap [L,L]=1$; thus $a=1$.
Since $a$ is arbitrary, we conclude $A \cap [E,E]=1$.
Note that the previous argument is still valid when $E$ is uncountable.

Now, assume that $A$ is divisible.
Then $A$ is an injective $\ZZ$-module, so $\Ext^1_\ZZ (G_{\ab}, A)=0$.
By Proposition~\ref{prop:abelian-fiber}, $E$ is bi-circularly orderable if and only if the extension class $[E]$ lies in $\Ext^1_\ZZ (G_{\ab}, A)=0$.
Therefore, $E$ is bi-circularly orderable if and only if the extension splits when $A$ is divisible.
\end{proof}

\begin{rmk} \label{rmk:when A is not divisible}
The splitting conclusion of Theorem~\ref{thm:infinite-torsion-equivalence} can fail when $A$ is not divisible.
To see this, take $G=\BS(1,4)$, and let $$ A:= \left\{ \frac{k}{3 \cdot 2^n} + \ZZ : n \geq 0 , k \in \ZZ \right\} < \QQ / \ZZ.$$
Then $A$ is an infinite torsion locally cyclic group.
Also, one can check that $A$ is not divisible since $\frac{1}{3}+\ZZ \not \in 3A$.
Since $G=\BS(1,4)$ is bi-orderable with $H_2(G;\ZZ)=0$ (see \cite[(5.3)]{robinson2010recent}),
by Corollary~\ref{Central_Extension_Criterion3-Schur},
for every central extension $1 \to A \to E \to G \to 1$, $E$ is bi-circularly orderable.
We will verify $H^2(G;A) \cong \ZZ / 3 \ZZ$.
From the universal coefficient theorem together with $H_2(G;\ZZ)=0$, we have
$$ H^2(G;A) \cong \Ext^1_{\ZZ}(G_{\ab},A).$$
Recall that $G_{\ab} \cong \ZZ \oplus \ZZ / 3 \ZZ$. Thus,
$$ \Ext^1_{\ZZ}(\ZZ \oplus \ZZ / 3 \ZZ,A) \cong
\Ext^1_{\ZZ}(\ZZ,A) \oplus \Ext^1_{\ZZ}(\ZZ / 3 \ZZ,A) \cong
A / 3A. $$
Note that $3A = \left\{ \frac{k}{2^n} + \ZZ : n \geq 0, k \in \ZZ \right\}$, and $A$ is generated by $3A$ together with $\frac{1}{3}+\ZZ \notin 3A$; hence $A/3A \cong \ZZ/3\ZZ$, so $H^2(G;A) \cong \ZZ / 3 \ZZ$.
The desired examples are obtained from a nontrivial class in $H^2(G;A)$.
\end{rmk}

\section{Bi-circular orderability of some amenable groups} \label{sec:InNilGp}

It is a classical fact that every finite circularly orderable group is cyclic.
From this fact, we know that circular orderability and bi-circular orderability are equivalent in the class of finite groups.
Obviously, these two notions are the same in the class of abelian groups.
We prove that these two notions are equivalent for locally nilpotent groups and
then characterize bi-circular orderability among locally virtually abelian circularly orderable groups and metabelian groups.

\subsection{Locally nilpotent groups}

Recall that $\Tor(G)$ is a (normal) subgroup of $G$ when $G$ is nilpotent \cite[Lemma 8.2.2]{epstein1992word}.
We start with the following case for finitely generated nilpotent groups.
\begin{thm} \label{CO&BCO_in_Nil}
 Let $G$ be a finitely generated nilpotent group. Then the following are equivalent.
 \begin{enumerate}
    \item $G$ is circularly orderable.
    \item $G$ is bi-circularly orderable.
    \item $\Tor(G) \cap [G,G]=1$ and $\Tor(G)$ is cyclic.
 \end{enumerate}
\end{thm}
The implication $(2)\Rightarrow(1)$ is immediate. We first prove $(2)\Leftrightarrow(3)$ using Theorem~\ref{BCO-characterization}.

\begin{proof}[Proof of $(2)\Leftrightarrow(3)$ in Theorem~\ref{CO&BCO_in_Nil}]
 Suppose that $G$ is bi-circularly orderable. Then Theorem~\ref{BCO-characterization} tells us that $\Tor(G) \cap [G,G]=1$ and $\Tor(G)$ is locally cyclic.
 Since $G$ is a finitely generated nilpotent group, $G$ is a Noetherian group.
 So, every subgroup of $G$ is finitely generated.
 This implies that $\Tor(G)$ is a finitely generated subgroup of $G$, so $\Tor(G)$ is cyclic.

 Conversely, assume that $\Tor(G) \cap [G,G]=1$ and $\Tor(G)$ is cyclic.
 Due to Theorem~\ref{BCO-characterization}, the only remaining thing to show is that $G/\langle \Tor(G) \rangle$ is bi-orderable.
 Since $G$ is finitely generated nilpotent, so is the quotient group $G/\langle \Tor(G) \rangle$.
 In addition, $G/\langle \Tor(G) \rangle$ is torsion-free.
 Assume that $x \Tor(G) \in G/\langle \Tor(G) \rangle$ is a torsion element.
 Then for some $n \geq 1$, $x^n \in \Tor(G)$.
 Hence, for some $m \geq 1$, $(x^n)^m=1$.
 This means $x \in \Tor(G)$ so $x \Tor(G)$ is the identity of $G/\langle \Tor(G) \rangle$.

 Namely, $G/\langle \Tor(G) \rangle$ is a torsion-free nilpotent group.
 Since a torsion-free nilpotent group is bi-orderable (\cite[Lemma 2.11]{MR3522128} and \cite{deroin2014groups}), $G/\langle \Tor(G) \rangle$ is bi-orderable.
\end{proof}

For the remaining implication, we use the following lemma.
\begin{lem} \label{CO CAG}
 Let $G$ be an amenable group.
 If $G$ is circularly orderable, then $\Tor(G) \cap [G,G] = 1$.
\end{lem}
\begin{proof}
 First, suppose that $G$ is countable. Since $G$ is circularly orderable, there exists an injective homomorphism $f: G \to \Homeo_+(S^1)$.
 Let $\rot:\Homeo_+(S^1) \to \RR/\ZZ$ be the rotation number function.
 Since $G$ is amenable, the composition $$ \rot \circ f : G \to \RR / \ZZ $$ is a homomorphism \cite[Proof of Lemma 4.8]{bell2021promoting}.
 Since $\RR / \ZZ$ is abelian, we have $[G,G] \subset \ker(\rot \circ f)$.
 Choose $g \in \Tor(G)$. If $g$ is nontrivial, then $f(g)$ is a nonidentity finite-order circle homeomorphism, hence conjugate to a nontrivial rotation.
 Thus, $\rot \circ f (g) \neq 0 \in \RR / \ZZ$.
 Therefore, we obtain that $\Tor(G) \cap [G,G]$ is trivial in the countable case.

 For arbitrary $G$, take $t \in \Tor(G) \cap [G,G]$ and express $t$ as a finite product of commutators, $$ t = [g_1,g_2] \cdots [g_{2m-1},g_{2m}].$$
 Let $H$ be the subgroup generated by $g_1, \cdots , g_{2m}$.
 Then $H$ is finitely generated, amenable, and circularly orderable.
 Since $t \in \Tor(H) \cap [H,H]$, by applying the countable case, we conclude $t=1$.
 Since $t$ is arbitrary, we complete the proof.
\end{proof}

\begin{proof}[Proof of $(1)\Rightarrow(3)$ in Theorem~\ref{CO&BCO_in_Nil}]
 Suppose that $G$ is a finitely generated nilpotent group which is circularly orderable.
 Since $G$ is nilpotent, it is amenable, so Lemma~\ref{CO CAG} gives $\Tor(G) \cap [G,G] = 1$.
 Since $G$ is a finitely generated nilpotent group, $\Tor(G)$ is finite \cite[Lemma 8.2.2]{epstein1992word}.
 Due to \cite[Lemma 3.1]{baik2018spaces}, $\Tor(G)$ is cyclic.
\end{proof}

Using Lemma~\ref{Locally_BCO}, we have the following result.

\begin{cor} \label{cor:local_nil CO-BCO}
 Let $G$ be a locally nilpotent group.
 Then $G$ is circularly orderable if and only if $G$ is bi-circularly orderable.
\end{cor}
\begin{proof}
It is trivial that being bi-circularly orderable implies circular orderability.
To prove the converse, assume that $G$ is circularly orderable.
Let $H$ be an arbitrary finitely generated subgroup of $G$.
Then $H$ is a finitely generated nilpotent group.
By Theorem~\ref{CO&BCO_in_Nil}, $H$ is bi-circularly orderable.
Since $H$ is arbitrary, Lemma~\ref{Locally_BCO} implies that $G$ is bi-circularly orderable.
\end{proof}

\begin{rmk}
The equivalence in Theorem~\ref{CO&BCO_in_Nil} does not extend to solvable or virtually nilpotent groups.
The Klein bottle group
$$K = \left\langle x,y \ \left| \ y^{-1}xy=x^{-1} \right.\right\rangle$$
is solvable and virtually abelian.
It fits into the short exact sequence
$$ 1 \longrightarrow \ZZ=\langle x \rangle \longrightarrow K \overset{p}{\longrightarrow} \ZZ \longrightarrow 1, $$
where $p(x)=0$ and $p(y)=1$. Since both the kernel and quotient are left-orderable,
$K$ is left-orderable and hence circularly orderable.
However, $K$ is torsion-free and not bi-orderable, so Theorem~\ref{BCO-characterization} shows that it is not bi-circularly orderable.
\end{rmk}

\subsection{Locally virtually abelian groups} \label{subsec:virtually-abelian}

The Klein bottle example shows that circular orderability alone does not imply bi-circular orderability for virtually abelian groups.
Indeed, among circularly orderable virtually abelian groups, the failure is always detected by genuine generalized torsion elements.
More precisely, we will show that every generalized-torsion-free virtually abelian group is abelian.
Consequently, if $G$ is a virtually abelian group which is not abelian, then $G$ contains a generalized torsion element.
We will show that this group is actually not bi-circularly orderable.
To prove this, we need the following observation.

\begin{lem} \label{lem:nontrivial-commutator GT}
Let $G$ be a virtually abelian group.
Then every nontrivial commutator is a generalized torsion element.
\end{lem}
\begin{proof}
 Choose $x,y \in G$ with $[x,y] \neq 1$. Then $[x^m,y^n]=1$ for some positive $m,n \in \ZZ$.
 By Lemma 3.2 in \cite{naylor2016generalized},
 for all integers $p,q > 0$, the commutator $[x^p,y^q]$ is a product of conjugates of $[x,y]$. It follows that $[x,y]$ is a generalized torsion element.
\end{proof}

We note that Lemma~\ref{lem:nontrivial-commutator GT} also follows by applying \cite[Theorem~1.1]{bastosMendonca2024infinite} to $\langle x,y \rangle$.
The subgroup $H := \langle x,y \rangle$ is a finitely generated virtually abelian group, and $[x,y]$ maps to $0$ in $H_{ab}$.
The following proposition is an immediate consequence of Lemma~\ref{lem:nontrivial-commutator GT}.

\begin{prop}\label{prop:GTF-virtually-abelian}
A generalized-torsion-free virtually abelian group is abelian.
\end{prop}
\begin{proof}
Let $G$ be a generalized-torsion-free virtually abelian group and choose $x,y \in G$.
Since $G$ is virtually abelian, either $[x,y]=1$ or $[x,y]$ is a generalized torsion element from Lemma~\ref{lem:nontrivial-commutator GT}.
Since $G$ does not contain any generalized torsion elements, we have $[x,y]=1$.
Since $x,y$ are arbitrary, $G$ is abelian.
\end{proof}

Now we establish the main result in this subsection.
Recall that a group $G$ is \emph{locally virtually abelian} if every finitely generated subgroup of $G$ is virtually abelian.

\begin{thm}\label{thm:locally-virtually-abelian}
Let $G$ be circularly orderable and locally virtually abelian.
The following are equivalent:
\begin{enumerate}
    \item $G$ is bi-circularly orderable;
    \item $G$ is genuine-generalized-torsion-free;
    \item $G$ is abelian.
\end{enumerate}
In particular, $H$ is circularly orderable if and only if $H$ is bi-circularly orderable when $H$ is a locally virtually abelian genuine-generalized-torsion-free group.
\end{thm}
\begin{proof}
The implication (1)$\Rightarrow$(2) is directly obtained from Proposition~\ref{BCO-noGT}.
Also, on an abelian group, any left-invariant circular order is also right-invariant; thus we get (3)$\Rightarrow$(1).

To complete the proof, we will prove the implication (2)$\Rightarrow$(3).
Assume (2), and choose $x,y \in G$. Put $H:=\langle x,y \rangle$.
Since $H$ is virtually abelian, by Lemma~\ref{lem:nontrivial-commutator GT}, either $[x,y]=1$ or $[x,y]$ is a generalized torsion element.
Assume that $[x,y]$ is a generalized torsion element.
Since $G$ is genuine-generalized-torsion-free, $[x,y]$ is a torsion element.
Since $H$ is circularly orderable and amenable, Lemma~\ref{CO CAG} tells us that $\Tor(H) \cap [H,H]=1$.
This means $[x,y]=1$. This contradicts the assumption that $[x,y]$ is a generalized torsion element.
Therefore, $[x,y]=1$ and $G$ is abelian.
\end{proof}

\subsection{Metabelian groups} \label{subsec:Metabelian}

In this subsection, we concentrate on the class of metabelian groups.
Recall that a group $G$ is metabelian if its commutator subgroup is abelian.
Namely, a metabelian group is a solvable group of derived length at most 2.
We begin with the following statement for amenable groups.

\begin{cor} \label{cor:amenable-CO-GGTF; BCO}
 Let $G$ be an amenable genuine-generalized-torsion-free circularly orderable group.
 Then $G$ is bi-circularly orderable if and only if $G/ \Tor(G) $ is bi-orderable.
\end{cor}
\begin{proof}
 The only if direction follows immediately from Theorem~\ref{BCO-characterization}.
 For the converse, recall that $\Tor(G)$ is a normal subgroup of $G$ (\cite[Corollary 1]{ito2024group}).
 We will apply Theorem~\ref{BCO-characterization}.
 Thus, it suffices to prove that $\Tor(G) \cap [G,G]=1$ and $\langle \Tor(G) \rangle$ is locally cyclic.
 By Lemma~\ref{CO CAG}, $\Tor(G) \cap [G,G]=1$, so it remains to show that $\langle \Tor(G) \rangle$ is locally cyclic.

 Consider $[\Tor(G),G]=\langle aba^{-1}b^{-1} \rangle$ where $a \in \Tor(G), b \in G$.
 Since $\Tor(G) \vartriangleleft G$, we obtain $$ [\Tor(G),G] < \Tor(G) \cap [G,G]=1. $$
 This implies that $\Tor(G)$ is contained in $Z(G)$. Thus, $\Tor(G)$ is abelian.
 Choose a finitely generated subgroup $H$ of $\Tor(G)$.
 Since $H$ is a finitely generated abelian group with $H<\Tor(G)$, $H$ is a finite abelian group.
 Since $H<G$ is circularly orderable, we have that $H$ is cyclic.
 Since $H$ is arbitrary, we conclude that $\Tor(G)$ is locally cyclic.
\end{proof}

From the result above, we can deduce the following statement.

\begin{cor} \label{cor:metabelian; BCO GGTF}
 Let $G$ be a metabelian circularly orderable group.
 Then $G$ is bi-circularly orderable if and only if $G$ is genuine-generalized-torsion-free.
 In particular, $H$ is circularly orderable if and only if $H$ is bi-circularly orderable when $H$ is a metabelian genuine-generalized-torsion-free group.
\end{cor}
\begin{proof}
 The only if direction follows from Proposition~\ref{BCO-noGT}. For the opposite direction, we suppose that $G$ is genuine-generalized-torsion-free.
 Recall that $G/\Tor(G)$ is metabelian and generalized-torsion-free (see \cite[Theorem 1]{ito2024group}).
 Since $G$ is metabelian, it is amenable, and every generalized-torsion-free metabelian group is bi-orderable
 (see \cite[Introduction]{bludov2003ordering});
 therefore, Corollary~\ref{cor:amenable-CO-GGTF; BCO} implies that $G$ is bi-circularly orderable.
\end{proof}

\begin{rmk}
 We cannot extend Corollary~\ref{cor:metabelian; BCO GGTF} to general solvable groups and metanilpotent groups.
 In particular, there exists a circularly orderable solvable group of derived length $3$ that is genuine-generalized-torsion-free but not bi-circularly orderable.
 This group is indeed a (class-2 nilpotent)-by-$\ZZ$ group.
 Let $G=(N\rtimes\langle d\rangle) / H $ be the group constructed in Example 3.1 in \cite{bludov2003ordering}.
 Bludov and Lapshina show that $G$ has derived length $3$, is generalized-torsion-free, and admits no bi-ordering.
 From Fact~\ref{BO&BCO TF}, $G$ is not bi-circularly orderable.
 Since $G$ is torsion-free, the kernel $N/H$ of the projection $G \to \ZZ \cong \langle d \rangle$ is also torsion-free.
 Since $N/H$ is also nilpotent, $N/H$ is bi-orderable.
 Hence, $G$ is left-orderable and therefore circularly orderable.
\end{rmk}

\vspace{0.6cm}

\noindent \textbf{Acknowledgments.}
The authors thank Khanh Le for discussions about Proposition~\ref{BCO-noGT}.
The first author was supported by the National Research Foundation of Korea (NRF) grant funded by the Korean government (MSIT) (No.\ RS-2025-00513595).
The second author was supported by BK21 SNU Mathematical Sciences Division.

\vspace{0.4cm}

\noindent \textbf{AI disclosure.}
During a conversation with ChatGPT, the authors became aware of the fact that every bi-circularly orderable group $G$ satisfies $\Tor(G) \cap [G,G]=1$.
This observation motivated the present work.
The authors developed all the proofs in this paper themselves, with the sole exception of Lemma~\ref{Locally_BCO}.
The authors used ChatGPT to check the grammar, prove Lemma~\ref{Locally_BCO}, find references, create Figure~\ref{Fig:Implications}, and simplify some proofs.
The authors take full responsibility for this final version.



\begin{thebibliography}{99}

\bibitem{baik2018spaces}
H.~Baik and E.~Samperton.
\newblock Spaces of invariant circular orders of groups.
\newblock {\em Groups, Geometry, and Dynamics}, 12(2):721--763, 2018.
\newblock DOI: \url{https://doi.org/10.4171/GGD/454}.

\bibitem{bastosMendonca2024infinite}
R.~Bastos and L.~Mendon\c{c}a.
\newblock Generalized torsion elements in infinite groups.
\newblock {\em Proceedings of the American Mathematical Society}, 153(12):5171--5181, 2025.
\newblock DOI: \url{https://doi.org/10.1090/proc/17454}.

\bibitem{bastos2024generalized}
R.~Bastos, C.~Schneider, and D.~Silveira.
\newblock Generalized torsion elements in groups.
\newblock {\em Archiv der Mathematik}, 122(2):121--131, 2024.
\newblock DOI: \url{https://doi.org/10.1007/s00013-023-01931-5}.

\bibitem{bell2021promoting}
J.~Bell, A.~Clay, and T.~Ghaswala.
\newblock Promoting circular-orderability to left-orderability.
\newblock {\em Annales de l'Institut Fourier}, 71(1):175--201, 2021.
\newblock DOI: \url{https://doi.org/10.5802/aif.3394}.

\bibitem{berrick2011acyclic}
A.~J. Berrick.
\newblock The acyclic group dichotomy.
\newblock {\em Journal of Algebra}, 326(1):47--58, 2011.
\newblock DOI: \url{https://doi.org/10.1016/j.jalgebra.2010.05.009}.

\bibitem{bludov2003ordering}
V.~V. Bludov and E.~S. Lapshina.
\newblock On ordering the groups with nilpotent commutant.
\newblock {\em Siberian Mathematical Journal}, 44(3):405--410, 2003.
\newblock DOI: \url{https://doi.org/10.1023/A:1023852428807}.

\bibitem{mura1977orderable}
R.~Botto Mura and A.~Rhemtulla.
\newblock {\em Orderable groups}, volume~27 of
{\em Lecture Notes in Pure and Applied Mathematics}.
\newblock Marcel Dekker, New York and Basel, 1977.

\bibitem{boyer2013spaces}
S.~Boyer, C.~McA. Gordon, and L.~Watson.
\newblock On $L$-spaces and left-orderable fundamental groups.
\newblock {\em Mathematische Annalen}, 356(4):1213--1245, 2013.
\newblock DOI: \url{https://doi.org/10.1007/s00208-012-0852-7}.

\bibitem{brodskii1984equations}
S.~D. Brodskii.
\newblock Equations over groups, and groups with one defining relation.
\newblock {\em Siberian Mathematical Journal}, 25(2):235--251, 1984.
\newblock DOI: \url{https://doi.org/10.1007/BF00971461}.

\bibitem{burns1972note}
R.~G. Burns and V.~W.~D. Hale.
\newblock A note on group rings of certain torsion-free groups.
\newblock {\em Canadian Mathematical Bulletin}, 15(3):441--445, 1972.
\newblock DOI: \url{https://doi.org/10.4153/cmb-1972-080-3}.

\bibitem{caiClay2025amalgams}
T.~W. Cai and A.~Clay.
\newblock Generalized torsion in amalgams.
\newblock arXiv:2504.08084v1, 2025.
\newblock Version 1, 10 April 2025.
\newblock \url{https://arxiv.org/abs/2504.08084v1}.

\bibitem{calegari2004circular}
D.~Calegari.
\newblock Circular groups, planar groups, and the Euler class.
\newblock {\em Geometry \& Topology Monographs}, 7:431--491, 2004.
\newblock DOI: \url{https://doi.org/10.2140/gtm.2004.7.431}.

\bibitem{chiswell2006locally}
I.~M. Chiswell.
\newblock Locally invariant orders on groups.
\newblock {\em International Journal of Algebra and Computation},
  16(6):1161--1179, 2006.
\newblock DOI: \url{https://doi.org/10.1142/s0218196706003463}.

\bibitem{clay2023orderable}
A.~Clay.
\newblock {\em Orderable groups minicourse notes}.
\newblock Notes for a minicourse in Montreal, April 24--26, 2023.
\newblock \url{https://adamjclay.github.io/montreal_notes.pdf}.

\bibitem{clayGhaswala2021direct}
A.~Clay and T.~Ghaswala.
\newblock Circularly ordering direct products and the obstruction to left-orderability.
\newblock {\em Pacific Journal of Mathematics}, 312(2):401--419, 2021.
\newblock DOI: \url{https://doi.org/10.2140/pjm.2021.312.401}.

\bibitem{clay2016ordered}
A.~Clay and D.~Rolfsen.
\newblock {\em Ordered groups and topology}, volume~176 of
{\em Graduate Studies in Mathematics}.
\newblock American Mathematical Society, Providence, RI, 2016.
\newblock DOI: \url{https://doi.org/10.1090/gsm/176}.

\bibitem{deroin2014groups}
B.~Deroin, A.~Navas, and C.~Rivas.
\newblock Groups, orders, and dynamics.
\newblock arXiv:1408.5805, 2014.
\newblock \url{https://arxiv.org/abs/1408.5805}.

\bibitem{epstein1992word}
D.~B.~A. Epstein, J.~W. Cannon, D.~F. Holt, S.~V.~F. Levy, M.~S. Paterson, and W.~P. Thurston.
\newblock {\em Word processing in groups}.
\newblock Jones and Bartlett Publishers, Boston, 1992.

\bibitem{fuchs2011partially}
L.~Fuchs.
\newblock {\em Partially ordered algebraic systems}.
\newblock Pergamon Press, Oxford and New York, 1963.

\bibitem{funarWolff2005representations}
L.~Funar and M.~Wolff.
\newblock Non-injective representations of a closed surface group into $\mathrm{PSL}(2,\mathbb{R})$.
\newblock {\em Mathematical Proceedings of the Cambridge Philosophical Society}, 142(2):289--304, 2007.
\newblock DOI: \url{https://doi.org/10.1017/S0305004106009601}.

\bibitem{ghys2001groups}
{\'E}.~Ghys.
\newblock Groups acting on the circle.
\newblock {\em L'Enseignement Math\'ematique}, (2) 47(3--4):329--407, 2001.

\bibitem{giraudet2018first}
M.~Giraudet, G.~Leloup, and F.~Lucas.
\newblock First order theory of cyclically ordered groups.
\newblock {\em Annals of Pure and Applied Logic}, 169(9):896--927, 2018.
\newblock DOI: \url{https://doi.org/10.1016/j.apal.2018.04.007}.

\bibitem{goldman1988topological}
W.~M. Goldman.
\newblock Topological components of spaces of representations.
\newblock {\em Inventiones mathematicae}, 93(3):557--607, 1988.
\newblock DOI: \url{https://doi.org/10.1007/BF01410200}.

\bibitem{hillman2002four}
J.~A. Hillman.
\newblock {\em Four-manifolds, geometries and knots}, volume~5 of
{\em Geometry \& Topology Monographs}.
\newblock Geometry \& Topology Publications, Coventry, 2002.
\newblock DOI: \url{https://doi.org/10.2140/gtm.2002.5}.

\bibitem{holder1901axiome}
O.~H{\"o}lder.
\newblock Die Axiome der Quantit{\"a}t und die Lehre vom Mass.
\newblock {\em Ber. Verh. S{\"a}chs. Ges. Wiss. Leipzig, Math.-Phys. Cl.},
53:1--64, 1901.

\bibitem{ito2024group}
T.~Ito.
\newblock On a group whose generalized torsion elements are torsion elements.
\newblock {\em Communications in Algebra}, 52(3):1271--1276, 2024.
\newblock DOI: \url{https://doi.org/10.1080/00927872.2023.2260485}.

\bibitem{ivanov2024non}
M.~Ivanov.
\newblock Non-abelian tensor product and circular orderability of groups.
\newblock {\em Topology and its Applications}, 358:109111, 2024.
\newblock DOI: \url{https://doi.org/10.1016/j.topol.2024.109111}.

\bibitem{levi1942ordered}
F.~W. Levi.
\newblock Ordered groups.
\newblock {\em Proceedings of the Indian Academy of Sciences, Section A},
16(4):256--263, 1942.
\newblock DOI: \url{https://doi.org/10.1007/bf03174799}.

\bibitem{mann2019characterization}
K.~Mann and M.~Wolff.
\newblock A characterization of Fuchsian actions by topological rigidity.
\newblock {\em Pacific Journal of Mathematics}, 302(1):181--200, 2019.
\newblock DOI: \url{https://doi.org/10.2140/pjm.2019.302.181}.

\bibitem{MR3522128}
D.~W. Morris, J.~Morris, and G.~Verret.
\newblock Isomorphisms of {C}ayley graphs on nilpotent groups.
\newblock {\em New York Journal of Mathematics}, 22:453--467, 2016.

\bibitem{navas2009circle}
A.~Navas.
\newblock {\em Groups of Circle Diffeomorphisms}.
\newblock Chicago Lectures in Mathematics, University of Chicago Press, Chicago, IL, 2011.
\newblock Section and result numbers refer to arXiv:math/0607481v3, 28 May 2009, \url{https://arxiv.org/abs/math/0607481v3}.

\bibitem{naylor2016generalized}
G.~Naylor and D.~Rolfsen.
\newblock Generalized torsion in knot groups.
\newblock {\em Canadian Mathematical Bulletin}, 59(1):182--189, 2016.
\newblock DOI: \url{https://doi.org/10.4153/CMB-2015-004-4}.

\bibitem{1Russ1}
G.~G. Pestov.
\newblock Issledovaniya po uporyadochennym gruppam i polyam v Tomskom gosudarstvennom universitete
[Research on ordered groups and fields at Tomsk State University].
\newblock {\em Vestnik Tomskogo Gosudarstvennogo Universiteta. Matematika i Mekhanika},
no.~3(15), 41--58, 2011. In Russian.

\bibitem{robinson2010recent}
D.~J.~S. Robinson.
\newblock Recent results on generalized Baumslag--Solitar groups.
\newblock {\em Note di Matematica}, 30, suppl.~1:37--53, 2010.

\bibitem{schenkman1965group}
E.~Schenkman.
\newblock {\em Group theory}.
\newblock D. Van Nostrand Co., Inc., Princeton, N.J.-Toronto, Ont.-London, 1965.

\bibitem{swierczkowski1959BCO}
S.~\'Swierczkowski.
\newblock On cyclically ordered groups.
\newblock {\em Fundamenta Mathematicae}, 47(2):161--166, 1959.
\newblock DOI: \url{https://doi.org/10.4064/fm-47-2-161-166}.

\bibitem{weibel1994introduction}
C.~A. Weibel.
\newblock {\em An introduction to homological algebra}.
\newblock Cambridge University Press, 1994.

\bibitem{wood1971bundles}
J.~W. Wood.
\newblock Bundles with totally disconnected structure group.
\newblock {\em Commentarii mathematici helvetici}, 46(1):257--273, 1971.
\newblock DOI: \url{https://doi.org/10.1007/BF02566843}.

\bibitem{zbMATH04173247}
A.~I. Zabarina and G.~G. Pestov.
\newblock On a criterion for cyclic orderability of a group.
\newblock {\em Uporyad. Mnozhestva Reshetki}, 9:19--24, 1986. In Russian.

\bibitem{zheleva1976cyclically}
S.~D. Zheleva.
\newblock Cyclically ordered groups.
\newblock {\em Siberian Mathematical Journal}, 17(5):773--777, 1976.
\newblock DOI: \url{https://doi.org/10.1007/bf00966376}.

\end{thebibliography}
\end{document}